\documentclass[11pt,reqno]{amsart}
\usepackage{amsgen, amstext,amsbsy,amsopn, amsthm, amsfonts,amssymb,amscd,amsmath,euscript,enumerate,url,verbatim,calc,xypic,tikz}
\usepackage{hyperref}
\usepackage{MnSymbol}
\usepackage{pgfkeys}
\usepackage{mathtools}
\usepackage{eqnarray,amsmath}

\let\emptyset\varnothing

\def\multiset#1#2{\ensuremath{\left(\kern-.3em\left(\genfrac{}{}{0pt}{}{#1}{#2}\right)\kern-.3em\right)}}

\usetikzlibrary{arrows}
\newcommand{\midarrow}{\tikz \draw[-triangle 90] (0,0) -- +(.1,0);}
\usepackage{latexsym}
\usepackage{graphics}
\usepackage{color}
\usepackage{lastpage}
\usepackage{fancyhdr}
\usepackage{multirow}
\allowdisplaybreaks
\usepackage{graphicx}
\graphicspath{ {F:/IMAGES/} }

\newcommand{\supp}{\operatorname{supp}}
\newcommand{\lcm}{\operatorname{lcm}}

\newcommand{\Ass}{\operatorname{Ass}}

\newcommand{\rad}{\operatorname{rad}}

\newcommand{\sdefect}{\operatorname{sdefect}}

\newcommand{\proset}{\,\mathrel{\lower 4pt\hbox{$\scriptscriptstyle/$}
		\mkern -14mu\subseteq }\,} 

\newtheorem{theorem}{Theorem}[section]
\newtheorem{corollary}[theorem]{Corollary}
\newtheorem{lemma}[theorem]{Lemma}
\newtheorem{proposition}[theorem]{Proposition}

	\usepackage{amsmath}
	\newtheorem{notation}[theorem]{Notation}

	\theoremstyle{definition}
	
	\newtheorem{remark}[theorem]{Remark}
	\newtheorem{definition}[theorem]{Definition}

	\newtheorem{example}[theorem]{Example}
	\title[Comparing Symbolic Powers of edge ideals of $k$-edge weighted VEW graphs] {Comparing Symbolic Powers of edge ideals of $k-$edge weighted VEW graphs}
	\author[D.K. Pradhan ]{Dipak Kumar Pradhan$^*$  }

	\thanks{AMS Classification 2010: 05C22, 13D02, 13D45, 05C25, 05C38, 05E40}
	\thanks{$^*$ Corresponding author}

\address{Department of Mathematics, S.N. Degree College, Kendrapara, Utkal University,  Odisha, INDIA - 754220.}\email{dipakmaths123@gmail.com}

\begin{document}
		\maketitle
		
		\begin{abstract}
			Let $D$ be a $k-$edge weighted VEW graph with  underlying graph $G$ and  $I(D), I(G) $ be the edge ideals corresponding to $D$ and $G,$ respectively.  When elements of $V^*(D)$ (i.e., non-source vertices with weight $\neq k$) are sinks, we give an explicit description of the symbolic powers of $I(D)$ using the concept of strong vertex covers, and  we show that the ordinary and symbolic powers of $I(D)$ and $I(G)$ behave in a similar way.
			We provide a method for finding all the minimal generators of $ I_{\subseteq C} $,  where   $ C $ is a  maximal strong vertex cover of  $D$ and  $ I_{\subseteq C} $ is the intersection of irreducible ideals
			associated to the strong vertex covers contained in  $C$.
  We characterize  all the maximal strong vertex covers of $D$  such that at most one edge is oriented into each of its vertices  and $w(x) \neq k$ if $\deg_D(x)\geq 2 $ for all $x \in V(D)$.
			Finally, if $ D $ is a $k-$edge weighted VEW  rooted tree with the
			degree of root is $ 1 $ and $ w(x) \neq k $ when $ \deg_D(x) \geq  2 $ for all $ x \in V(D) $, we show that  $ {I(D)}^{(s)} = {I(D)}^s $ for all $s \geq 2$.     
		\end{abstract}

\section{Introduction}
A \textit{directed graph} or\textit{ digraph} $D=(V(D),E(D))$ consists of a finite set $V(D)$ of vertices together with a prescribed collection $E(D)$ of ordered pairs of distinct vertices called edges or arrows. If $ (u,v) \in E(D),$ then we call it a directed edge, where the direction is from $ u $ to $ v $ and $ u $ (respectively $ v $) is called the initial vertex (respectively the terminal vertex). An oriented graph is a directed graph without multiple edges or loops. In other words, an oriented graph $D$ is a simple graph $G$ together with an orientation of its edges. 
An oriented graph $D$ is called vertex-edge weighted oriented if it is equipped with two weight functions $w:V(D)\longrightarrow \mathbb N$ and $w':E(D) \longrightarrow \mathbb N $. In fact, a vertex-edge weighted oriented graph (abbreviated as a VEW graph) $D$ is a quadruple $D=(V(D), E(D), w,w')$, where  $V(D)$ and  $E(D)$ are the vertex set and edge set,  respectively, the weight of a vertex $x_i\in V(D)$ is $w(x_i)$, denoted by $w_i$, and the weight of an edge $(x_i,x_j) \in E(D)$ is $w'((x_i,x_j))$ denoted by $w'_{(x_i,x_j)}$.     If       we fix weight of each edge as $k$, i.e., $w'_{(x_i,x_j)} = k$ for each edge $ (x_i,x_j) \in E(D)    $, 
then $D$ is called a {\rm $k-$edge weighted} VEW graph.  If $V(D)=\{x_1,\ldots ,x_n\},$ then we can regard each vertex $x_i$ as a variable and consider the polynomial ring $R=\mathbb{K}[x_1,\ldots ,x_n]$ over a field $\mathbb{K}$. Then the edge ideal of a $k-$edge weighted VEW graph $D$ is defined as
$$ I(D)  =  (x_i^{\min\{k,w(x_i)\}} x_j^{\max\{k,w(x_j)\}}~|~(x_i,x_j) \in E(D) ).$$

 The underlying graph of $ D $ is the simple graph $ G $ whose
vertex set is $V(G) = V(D) $ and whose edge set is $E(G)= \left\{
\{u,v\}~|~(u, v) \in E(D)  \right\}.$  The edge ideal of $ G $ is 
$I(G) = ( uv ~|~  \{u, v\} \in E(G) ).$
If $w_{(x_i,x_j)} = 1 $ for all $(x_i, x_j) \in E(D)  $ and $w(x_i)=1$ for all $x_i \in V(D)$, then $I(D) = I(G)$.    
Setting all edge weights to $1$, the VEW edge ideal yields the vertex weighted oriented ideal, which was initially studied in \cite{pitones}.

In this paper, we study {\rm $k-$edge weighted} VEW graphs, that is, VEW
graphs in which all edges have weight $k$. The edge ideal of a $k-$edge weighted VEW graph $D$ is defined as
$$ I(D)  =  (x_i^{\min\{k,w(x_i)\}} x_j^{\max\{k,w(x_j)\}}~|~(x_i,x_j) \in E(D) ).$$

If a vertex $x_i$ of $D$ is a source (i.e., it has only arrows leaving $x_i$), then we always assume $w(x_i)\leq k$. Indeed, if $w(x_i)>k$, then for every edge $(x_i,x_j)\in E(D)$ we have 
$x_i^{\min\{k,w(x_i)\}}x_j^{\max\{k,w(x_j)\}}=x_i^{k}x_j^{\max\{k,w(x_j)\}}$, because $\min\{k,w(x_i)\}=k$. Hence the generators of $I(D)$ involving $x_i$ do not depend on the exact value of $w(x_i)$ when $w(x_i)>k$. Therefore, we always assume $w(x_i)\le k$. Similarly, if a vertex $x_i$ of $D$ is a sink (i.e., it has only arrows coming towards $x_i$), we always assume $w(x_i)\ge k$. Indeed, if $w(x_i)<k$, then for every edge $(x_j,x_i)\in E(D)$ we have
$x_j^{\min\{k,w(x_j)\}}x_i^{\max\{k,w(x_i)\}}=x_j^{\min\{k,w(x_j)\}}x_i^{k}$, since $\max\{k,w(x_i)\}=k$. Hence the generators of $I(D)$ involving $x_i$ do not depend on the exact value of $w(x_i)$ when $w(x_i)<k$. Therefore, we always assume $w(x_i)\ge k$.  If $k=1$, then $ I(D)  =  (x_i x_j^{w(x_j)}~|~(x_i,x_j) \in E(D))$ is called edge ideal of a  $1-$edge weighted VEW graph. For edge ideal of any $1-$edge weighted VEW graph (i.e., weighted oriented graph), unmixedness, Cohen-Macaulayness, componentwise linearity, Castelnuovo-Mumford regularity and symbolic powers have been studied extensively in \cite{kanoy1,  cpr22, gmsv18, H.T-2018, kblo22,  kumar1,kumar2, kumar3, mandal1,mandal2,mandal3,mandal4, pitones, zhu}.	
\vspace{0.2cm}\\
In Section 2, we recall all the definitions and results which will be required for the rest of the paper. In Section 3,  we show that the $ m-$th symbolic power of edge ideal of a $k-$edge weighted VEW graph $D$, when the elements of $ V^*(D) $ are sinks, is the intersection of the  $m-$th powers of irreducible ideals associated to the strong vertex covers  (see Theorem \ref{sym.lemma.2}). In  Theorem \ref{sym.theorem.1}, we prove that the ordinary  and symbolic powers of edge ideal of a $k-$edge weighted VEW graph $D$ behaves in the similar way as in the edge ideal of its underlying graph $G$ in case of elements of $ V^*(D) $ are sinks.
\vspace*{0.2cm}\\
The difficulty in  studying  symbolic powers of edge ideals of $k-$edge weighted VEW graphs depends upon the structures of the irreducible ideals associated to the strong vertex covers and the number of strong vertex covers. In  general, the number of  strong vertex covers of a $k-$edge weighted VEW graph  is greater  than   the number of minimal vertex covers of its underlying graph and this is due to the value of $k$,  weights on its vertices and orientation of its edges. So the study of symbolic powers of edge ideals of $k-$edge weighted VEW graphs is more difficult than that of simple graphs and weighted oriented graphs.  To compute the symbolic powers, we always find  the minimal generators of the intersections of irreducible ideals
associated to the strong vertex covers contained in a maximal strong vertex cover.  
In this paper,  we  give a direct formula for that in  Theorem \ref{minimalgenerator}  and it works for any $k-$edge weighted VEW graph.  
The main problem in the computation of symbolic power is to find all the maximal strong vertex covers. If $D$  satisfies the condition  `` at most one edge is oriented into each   vertex of $D$  and $w(x) \neq k$ if $\deg_D(x)\geq 2 $ for all $x \in V(D)$", we give one method to characterize all the maximal strong vertex covers.    
If $ D $ is a $k-$edge weighted VEW  rooted tree with
degree of root is $ 1 $ and $ w(x) \neq k $ whenever $ \deg_D(x) \geq  2 $ for all $ x \in V(D) $, then  $ {I(D)}^{(s)} = {I(D)}^s $ for all $s \geq 2$ (see  Theorem \ref{tree}).

\section{Preliminaries} \label{sec3}

In this section,  we recall some definitions and results regarding a $k-$edge weighted VEW graph $ D   $ and its underlying graph $ G .$ 
A vertex cover of $ G $ is a subset $ V^{\prime} \subseteq V(G)  $ such that for all $e \in E(G), $  $ e \cap V^{\prime} \neq \phi.$ A minimal vertex
cover is a vertex cover that is minimal with respect to inclusion.\\
The next two lemmas describe the symbolic powers of the edge ideals in terms of minimal vertex covers.
\begin{lemma}\cite[Lemma 2.5]{bocci2016}\label{o.s.1}
	Let $G$ be a graph on vertices $\{x_1,\ldots,x_n\},$  $ I=I(G)\subseteq k[x_1,\ldots,x_n]$ be the edge ideal of $G$ and $V_1,\ldots,V_r$ be the minimal vertex covers of $G.$ Let $P_j$ be the monomial prime ideal  generated by the variables in $V_j.$ Then $$I=P_1 \cap\cdots\cap P_r$$ and $$I^{(m)}=P_1^{m} \cap\cdots\cap P_r^{m}.$$
\end{lemma}

\begin{lemma}\cite[Lemma 2.6]{bocci2016}\label{o.s.2}
	Let $I \subseteq S$ be a squarefree monomial ideal with minimal primary decomposition $I=P_1\cap\cdots \cap P_r ~~with ~~P_j = (x_{j_1},\ldots ,x_{js_j})$ for $j= 1,\ldots ,r$. Then $ {x_1^{a_1}}\cdots {x_n^{a_n}} \in I^{(m)} \mbox{ if and only if } a_{j_1}+\cdots +a_{j_{s_j}}\geq m$ for $j=1,\ldots,r$.
	
\end{lemma}
Below we recall some definitions and results for the $k-$edge weighted VEW graph $D.$

\begin{definition}
	Let $D$ be a $k-$edge weighted VEW graph.	A vertex cover $ C $ of $ D $ is a subset of $  V(D)  $ such that if $ (x, y) \in E(D) ,$ then
	$ x \in C $ or  $ y \in C . $ A vertex cover $ C $ of $ D $ is minimal if each proper subset of $ C $ is not a
	vertex cover of $ D. $ We set $(C)$ to be the ideal generated by the variables in $C.$
\end{definition}
\begin{remark}\cite[Remark 3.2]{dipak}\label{s.v.00}
	Let $D$ be a $k-$edge weighted VEW graph with the underlying simple graph $G$. Then $ C $ is a minimal vertex cover of $ D $ if and only if $ C $ is a minimal vertex cover of $ G. $
\end{remark}
\begin{definition}
	Let $D$ be a $k-$edge weighted VEW graph.	Let $ x $ be a vertex of  $ D, $ then the sets $ N_D^+ (x) =	\{y : (x, y) \in E(D)\}  $ and  $ N_D^- (x) = \{y : (y, x) \in E(D)\}  $ are called the out-neighbourhood and the in-neighbourhood of $ x $, respectively. Moreover, the neighbourhood of $ x $ is the set $ N_D(x) = N_D^+ (x)\cup N_D^- (x)$ and $N_D[x]=N_D(x) \cup \{x\}$.  Define $\deg_D(x) = |N_D(x)|$ for  $ x \in V(D) $. For $S \subseteq V(D)$, set $\displaystyle{N_D^+(S) = \bigcup_{x \in S}N_D^+(x)}$.
A vertex $ x \in V(D) $ is called a source vertex if $N_D (x)= N_D^+ (x) .$ 
	A vertex $ x \in V(D) $ is called a sink vertex if $N_D (x)= N_D^- (x) .$  
\end{definition}

\begin{definition}\cite[Definition 3.4]{dipak}\label{L1L2L3}
	Let $ C $ be a vertex cover of a $k-$edge weighted VEW graph $ D $ and  $ C^c $ is the complement of $  C ,$ i.e., $ C^c = V(D) \setminus C. $ Then    	we define \vspace*{0cm}\\
	\hspace*{3cm}$ L_1(C) = \{x \in C ~|~ N_D^+ (x) \cap C^c \neq        \emptyset \}, $ \vspace*{0.2cm}\\
	\hspace*{2.85cm} $L_2(C) = \{x \in C ~|~x\notin L_1(C) ~\mbox{and}~  N_D^- (x) \cap C^c \neq   \emptyset \}$ and  \vspace*{0.2cm}\\ 
	\hspace*{2.8cm}  $ L_3(C) = C \setminus (L_1(C) \cup L_2(C))$.
\end{definition}

	\begin{lemma}\cite[Proposition 3.5]{dipak}\label{L3}  
	Let $ C $ be a vertex cover of a $k-$edge weighted VEW graph $ D  $.  Then $ L_3(C) =\{x\in  C~|~N_D(x) \subset C\}$. Moreover, $ L_3(C) =\emptyset $ if  and  only  if $ C $ is  a minimal vertex cover of $ D.$
\end{lemma}



	

\begin{remark}\cite[Remark 3.6]{dipak}\label{rem-sink-source}
	In a $k-$edge weighted VEW graph $D$, if $x$ is a source vertex, then $w(x) \leq k$, whereas if $x$ is a sink vertex, then $w(x) \geq k$.
\end{remark}

\begin{notation}
	Set $ V^{*}(D) = \{v \in V(D) \mid N_D^{-}(v) \neq \emptyset  ~\mbox{and}~ w(v) \neq k\}$, i.e., the set of non-source vertices of $D$ with weight $ \neq k$.  
\end{notation}

\begin{notation}
	Set $ V^{o}(D) = \{v \in V(D) \mid N_D^{-}(v) = \emptyset  ~\mbox{and}~ w(v) <   k\}$, i.e., the set of source vertices of $D$ with weight $ < k$.   
\end{notation}

\begin{definition}\cite[Definition 3.8]{dipak}
	A vertex cover $ C $ of $ D $ is strong if for each $ x \in L_3(C)  $, there is $(y, x) \in E(D)$
	such that $ y   \in L_2(C) \cup L_3(C)$ with $ y \in   V^{*}(D)$.
\end{definition}

\begin{remark}\cite[Remark 3.9]{dipak}\label{rem-3.9}
	A vertex cover $ C $ of $ D $ is strong if for each $ x \in L_3(C)  $ there exist $ y \in N_D^-(x) \cap  V^{*}(D) \cap [L_2(C) \cup L_3(C)]$.       
	A vertex cover $ C $ of $ D $ is not strong if for some $ x \in L_3(C)  $, either $ y   \in L_1(C) $, or   $ w(y) = k $, or $y$ is a source vertex  for all $ y \in N_D^-(x) $.       
\end{remark}

\begin{remark}\cite[Remark 3.9]{dipak}\label{VD}
	If $C=V(D)$, then  $ L_1(C) = \emptyset,$ $ L_2(C) = \emptyset, $ and $ L_3(C) =  V(D)$.	Therefore,  $ V(D) $  is  strong if and only if for each $ x \in V(D)  $ there exist $ y \in N_D^-(x) \cap  V^{*}(D)$.  
\end{remark}

\begin{example}
	Consider the  $7-$edge weighted VEW bipartite graph $D_1$ and the $8-$edge weighted VEW odd cycle $D_2$  as in Figure \ref{fig.8}.
	\begin{figure}[!ht]  
		\begin{tikzpicture}[scale=1.6]
			\begin{scope}[thick, every node/.style={sloped,allow upside down}] 
				\definecolor{ultramarine}{rgb}{0.07, 0.04, 0.56} 
				\definecolor{zaffre}{rgb}{0.0, 0.08, 0.66}

				\node at (2.8,-0.3) {$x_5$};
				\node at (4.8,-0.3) {$x_4$};
				\node at (2.5,1.65) {$x_{1}$};
				\node at (5.1,1.65) {$x_3$};
				\node at (3.8,2.7) {$x_2$};

				\node at (2.7,0.1) {$2$};  
				\node at (4.9,0.1) {$8$};
				\node at (2.3,1.3) {$1$};
				\node at (5.3,1.3) {$9$};
				\node at (3.5,2.5) {$8$}; 
				
				\node at (2.9,2.1) {$8$};  
				\node at (4.6,2.15) {$8$};
				\node at (5.15,0.6) {$8$};
				\node at (3.8,-0.4) {$8$};
				\node at (2.45,0.6) {$8$};

				\draw[fill] (3,0) --node {\midarrow}(4.6,0);
				\draw[fill] (4.6,0) --node {\midarrow}(5.1,1.3);
				\draw[fill] (3,0) --node {\midarrow}(2.5,1.3);
				\draw[fill] (3.8,2.4) --node {\midarrow}(5.1,1.3);
				\draw[fill] (2.5,1.3) --node {\midarrow}(3.8,2.4);

				\draw [fill] [fill] (3,0) circle [radius=0.04];
				\draw [fill] [fill] (4.6,0) circle [radius=0.04];
				\draw [fill] [fill] (5.1,1.3) circle [radius=0.04];
				\draw [fill] [fill] (3.8,2.4) circle [radius=0.04];
				\draw [fill] [fill] (2.5,1.3) circle [radius=0.04];

				\node at (3.8,-0.9) {$D_2$};

				\node at (0.3,0) {$x_6$};
				\node at (0.3,1.3) {$x_4$};
				\node at (0.3,2.6) {$x_{2}$};
				\node at (-2.3,0) {$x_5$};
				\node at (-2.3,1.3) {$x_3$};
				\node at (-2.3,2.6) {$x_{1}$};
				
				\node at (0,0.3) {$8$};
				\node at (0,1.6) {$5$};
				\node at (0,2.9) {$3$};
				\node at (-2,0.3) {$6$};
				\node at (-2,1.6) {$1$};
				\node at (-2,2.9) {$2$};

				\node at (-0.8,-0.3) {$7$};
				\node at (-1.2,0.8) {$7$};
				\node at (-0.8,1.5) {$7$};
				\node at (-1.2,2.1) {$7$};
				\node at (-0.8,2.9) {$7$};
				\node at (-0.8,1.5) {$7$};

				\draw [fill] [fill] (-2,0) circle [radius=0.04];
				\draw [fill] [fill] (-0,0) circle [radius=0.04];
				\draw [fill] [fill] (-2,1.3) circle [radius=0.04];
				\draw [fill] [fill] (-0,1.3) circle [radius=0.04];
				\draw [fill] [fill] (-2,2.6) circle [radius=0.04];
				\draw [fill] [fill] (-0,2.6) circle [radius=0.04];

				\draw[fill] (-2,2.6) --node {\midarrow}(-0,2.6);
				\draw[fill] (-0,2.6) --node {\midarrow}(-2,1.3);
				\draw[fill] (-2,1.3) --node {\midarrow}(-0,1.3);
				\draw[fill] (-0,1.3) --node {\midarrow}(-2,0);
				\draw[fill] (-2,0) --node {\midarrow}(-0,0);

				\node at (-1,-0.9) {$D_1$};
			\end{scope}
		\end{tikzpicture}
		\caption{Two  $k$-edge weighted VEW graphs}\label{fig.8} 
	\end{figure}
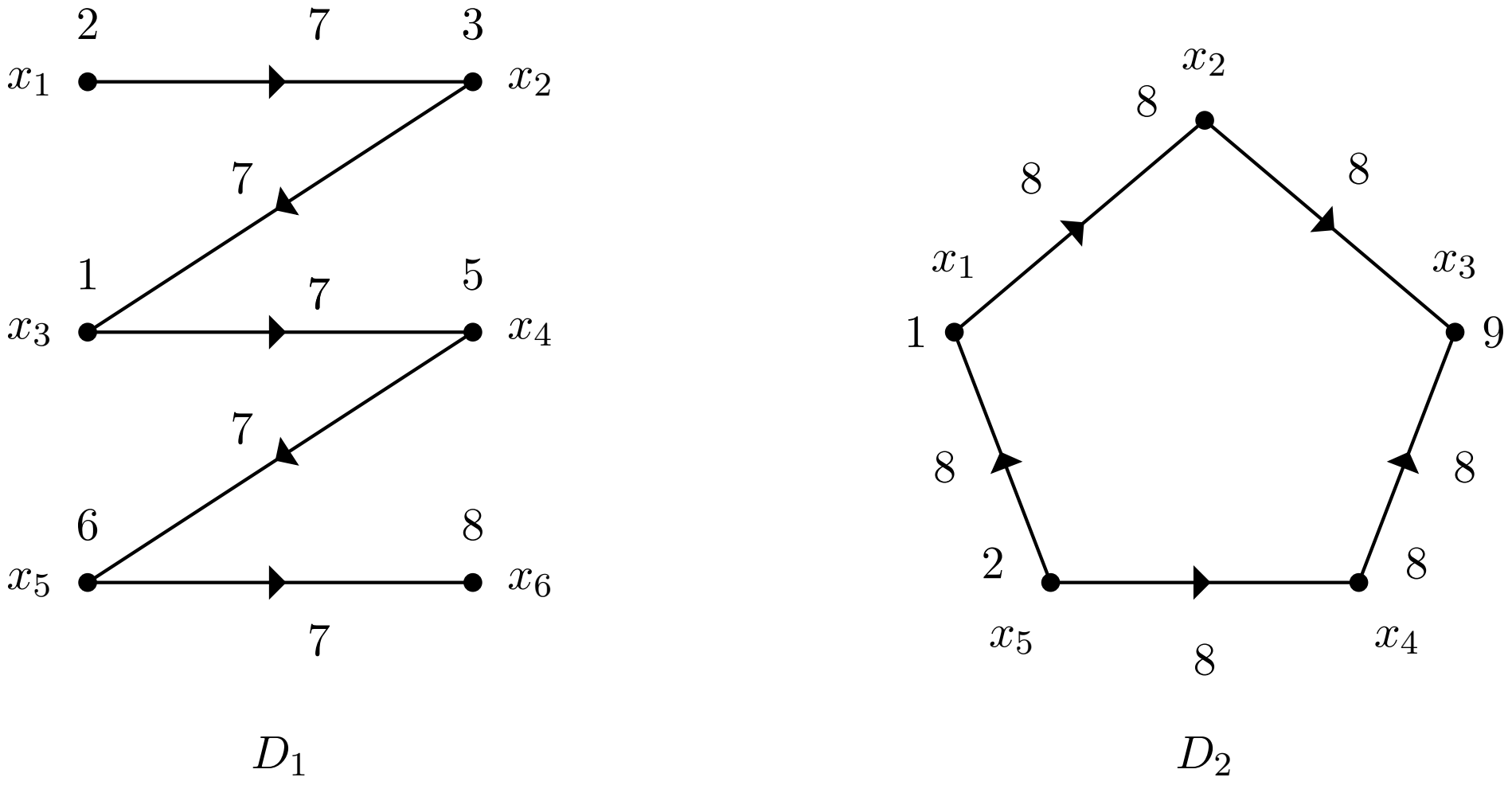
	
Consider one vertex cover $C_1=\{x_1,x_3,x_5,x_6\}$ of $D_1$. 	Note that $ V^*(D_1)= \{x_2,x_3,x_4,x_5,x_6 \}$. Here $L_1(C_1) = \{x_1,x_3\}$, $L_2(C_1) = \{x_5\}$ and $L_3(C_1) = \{x_6\}$. Since $x_5 \in N_{D_1}^-(x_6) \cap V^*({D_1})\cap L_2(C_1)$, $C_1$ is a strong vertex cover of $D_1$.  
Now, we consider one vertex cover $C_2=\{x_1,x_2,x_3,x_4\}$ of $D_2$.  Notice that $V^*(D_2)= \{x_1,x_3\}$. Here $L_1(C_2) = \emptyset$, $L_2(C_2) = \{x_1,x_4\}$ and $L_3(C_2) = \{x_2,x_3\}$. For $x_3 \in L_3(C_1)$, we have $ N_{D_2}^-(x_3) =\{x_2, x_4\}$ and $ \{x_2, x_4\} \cap V^*(D_2) = \phi $. Thus, $C_2$ is not a strong vertex cover of $D_2$.
	
\end{example}


			%
			%
			%
			%
			%
			%
			%

	\begin{lemma}\cite[Corollary 3.12]{dipak}\label{MV}
		If $ C $ is a minimal vertex cover of  $ D $, then $ C $ is strong.    
	\end{lemma}

\begin{definition}
	A $k-$edge weighted VEW graph $ D $ has the minimal-strong property if each
	strong vertex cover is a minimal vertex cover.
\end{definition}

\begin{definition}\cite[Definition 4.3]{dipak}
	Let $ C $ be a vertex cover of a $k-$edge weighted VEW graph $ D $. The irreducible ideal associated to $ C $ is the
	ideal
	
	$$I_C  =  ( \{x_i^{\min\{k, w(x_i)\}}~|~x_i \in L_1(C)   \}    \cup    \{x_j^{\max\{k, w(x_j)\}}~|~x_j \in  L_2(C) \cup L_3(C) \} )      .$$

\end{definition}

\begin{lemma}\cite[Lemma 4.4]{dipak}\label{edge}
	Let $ D $ be a $k-$edge weighted VEW graph. Then $ I(D) \subseteq  I_C $, for each vertex cover $ C $ of $ D $.

\end{lemma}

\begin{lemma}\cite[Lemma 4.5]{dipak}\label{v.c}
	Let $ D $ be  a $k-$edge weighted VEW  graph  such  that $  I(D) \subseteq (x_{i_1}^{a_1},\ldots,x_{i_s}^{a_s}).$ Then $ \{{x_{i_1}},\ldots,{x_{i_s}}\} $ is a vertex cover of $ D $.   	
\end{lemma}

The next lemma describes the irreducible decomposition of the edge ideal of a  $k-$edge weighted VEW graph $ D $.

\begin{lemma}\cite[Theorem 4.10, Remark 4.11]{dipak}\label{s.v.2}
	Let $ D $ be  a $k-$edge weighted VEW graph and $C_1,\ldots, C_s$ are the strong vertex covers of $ D ,$ then  the irredundant irreducible decomposition of $ I(D) $ is
	$$I(D) =  I_{C_1} \cap\cdots\cap I_{C_s} $$ 
	where each $ I_{C_i} = ( \{x_i^{\min\{k,w(x_i)\}}~|~x_i \in L_1(C_i)\} \cup \{x_j^{\max\{k,w(x_j)\}}~|~x_j \in L_2(C_i) \cup L_3(C_i)\} ) ,$   $ \rad(I_{C_i})=P_i = (C_i)$.
\end{lemma}
\begin{corollary}\cite[Remark 4.11]{dipak}\label{s.v.3}
	Let $ D $ be a $k-$edge weighted VEW graph. Then $ P $ is an associated 
	prime of $ I(D) $ if and only if $ P = (C) $ for some strong vertex cover $ C $ of $ D. $
\end{corollary}

Let $ I \subset R$ and $ I = Q_1\cap \cdots \cap Q_m $ be a primary decomposition of ideal $I$. For $ P \in \Ass(R/I), $
we denote $ Q_{\subseteq P} $ to be the intersection of all $ Q_i $ with 
$ \sqrt{Q_i} \subseteq P.  $ If $C$ is a  strong vertex cover of a $k-$edge weighted VEW graph $ D $, then $(C)  \in \Ass(R/I(D))$. 
We denote   $ I_{\subseteq {C}} $ as  $ I_{\subseteq {(C)}} $. In the following lemma, we write the \cite[Theorem 3.7]{cooper} for edge ideals of $k-$edge weighted VEW graphs.
\begin{lemma}\cite[Theorem 3.7]{cooper}\label{cooper} Let $I$ be the edge ideal of a $k-$edge weighted VEW graph $ D $ and $C_1,\ldots,C_r$ are the maximal strong vertex covers of $D.$ Then  $$I^{(s)}=(I_{\subseteq {C_1}})^s \cap\cdots\cap (I_{\subseteq {C_r}})^s.$$ 
\end{lemma}

\section{Symbolic Powers of $k-$edge weighted VEW Graphs}

In this section, we prove that  the ordinary and symbolic powers of edge ideals of  a $k-$edge weighted VEW graph and its underlying graph behaves in a similar fashion, when non-source vertices with weight $\neq k$ are sinks.

The following lemma gives a class of $k-$edge weighted VEW graphs which satisfy the minimal-strong property.

\begin{lemma}\label{minimal}
	Let $D$ be a $k-$edge weighted VEW graph.	If the elements of $ V^*(D) $ are sinks, then $ D $ has the minimal-strong property. 	
\end{lemma}

\begin{proof}
	Assume that elements of $ V^*(D) $ are sinks.
	Consider a strong vertex cover $C$ of $D$. If $ x \in  L_3(C)$, then there exists $(z, x) \in E(D)$ with  $z \in V^*(D)$. Its a contradiction because $z$ is a sink vertex and $(z, x) \in E(D)$. Therefore, $L_3(C) = \phi  $,    and  by Lemma \ref{L3}, $C$ is a minimal vertex cover. Hence, $ D $ has the minimal-strong property. 	
\end{proof}

%

\begin{lemma}\label{vertexset}
	Let $D$ be a $k-$edge weighted VEW graph. 
	Then $V(D)$ is a strong vertex cover if
	and only if $ N_D^+(V^{*}(D)) = V(D) $. If so, then $ I(D)^{(m)} = I(D)^m $ for all $ m \geq 2 $.

\end{lemma}

\begin{proof}
The first result follows from Lemma \ref{MV}.  If $ V(D) $ is the strong vertex cover of $ D ,$ by Corollary \ref{s.v.3}, $ P = (V(D)) $ is an associated prime of $ I(D) .$ Here $ P $ is the unique maximal associated prime in $\Ass(I(D)).$ Thus  by \cite[Lemma 3.3]{cooper}, we have 
 $ I(D)^{(m)} = I(D)^m $ for all $ m \geq 2 $.
\end{proof}

\begin{example}
	Consider the  $6-$edge weighted  VEW odd cycle $D$  as in Figure \ref{fig.0}.
	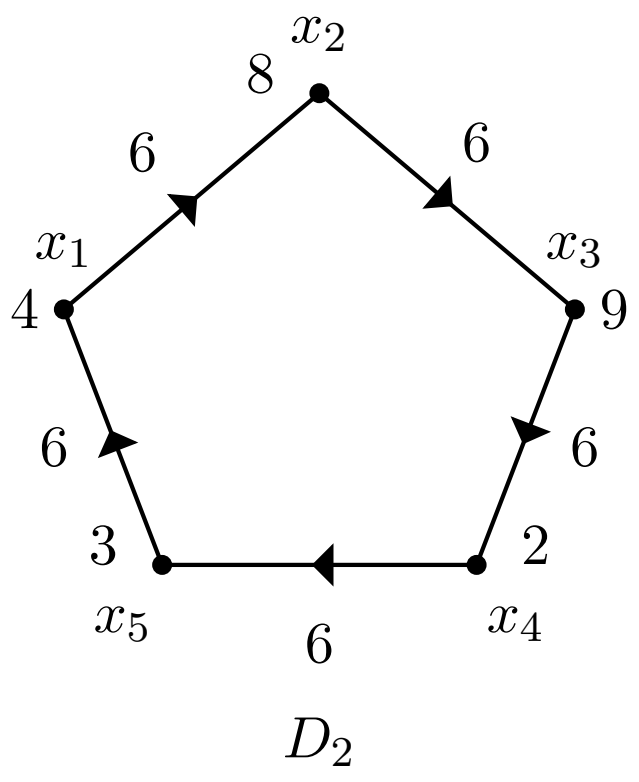
\begin{figure}[!ht]  
		\begin{tikzpicture}[scale=1.3]
			\begin{scope}[thick, every node/.style={sloped,allow upside down}] 
				\definecolor{ultramarine}{rgb}{0.07, 0.04, 0.56} 
				\definecolor{zaffre}{rgb}{0.0, 0.08, 0.66}

				\node at (2.8,-0.3) {$x_5$};
				\node at (4.8,-0.3) {$x_4$};
				\node at (2.5,1.6) {$x_{1}$};
				\node at (5.1,1.6) {$x_3$};
				\node at (3.8,2.7) {$x_2$};

				\node at (2.7,0.1) {$3$};  
				\node at (4.9,0.1) {$2$};
				\node at (2.3,1.3) {$4$};
				\node at (5.3,1.3) {$9$};
				\node at (3.5,2.5) {$8$}; 
				
				\node at (2.9,2.1) {$6$};  
				\node at (4.6,2.15) {$6$};
				\node at (5.15,0.6) {$6$};
				\node at (3.8,-0.4) {$6$};
				\node at (2.45,0.6) {$6$};

				\draw[fill] (4.6,0) --node {\midarrow}(3,0);
				\draw[fill] (5.1,1.3) --node {\midarrow}(4.6,0);
				\draw[fill] (3,0) --node {\midarrow}(2.5,1.3);
				\draw[fill] (3.8,2.4) --node {\midarrow}(5.1,1.3);
				\draw[fill] (2.5,1.3) --node {\midarrow}(3.8,2.4);

				\draw [fill] [fill] (3,0) circle [radius=0.04];
				\draw [fill] [fill] (4.6,0) circle [radius=0.04];
				\draw [fill] [fill] (5.1,1.3) circle [radius=0.04];
				\draw [fill] [fill] (3.8,2.4) circle [radius=0.04];
				\draw [fill] [fill] (2.5,1.3) circle [radius=0.04];

				\node at (3.8,-0.9) {$D_2$};

			\end{scope}
		\end{tikzpicture}
		\caption{A  $6$-edge weighted VEW odd cycle}\label{fig.0} 
	\end{figure}
Here $V(D) = V^*(D)= \{x_1,x_2,x_3,x_4,x_5 \}$.  Note that $ N_D^+(V^{*}(D)) = V(D) $. Then by Lemma \ref{vertexset},   $ I(D)^{(m)} = I(D)^m $ for all $ m \geq 2 $.

\end{example}


In the next result, we describe  the symbolic powers for edge ideals of  $k-$edge weighted VEW graphs, when
the elements of $ V^{*}(D)  $ are sinks, in terms of irreducible ideals associated to the strong vertex covers. 

\begin{theorem}\label{sym.lemma.2}
	Let $I = I(D)$ be the edge ideal of a $k-$edge weighted VEW graph $ D $ where  the elements of $ V^{*}(D)  $ are sinks and $ C_1,\ldots,C_s $ be the strong vertex covers of $ D .$   Then  the irredundant irreducible decomposition of $ I $ is
	$$ I= I_{C_1}\cap \cdots \cap I_{C_s}$$  and $$ I^{(m)}   = {I_{C_1}}^{m}\cap \cdots \cap {I_{C_s}}^{m} $$
	where each $ I_{C_i} = ( \{ x_j^k~|~x_j \in C_i \setminus [V^{*}(D)\cup V^o(D)  ]\} \cup \{ x_j^{  w(x_{j})}~|~x_j \in C_i \cap [V^{*}(D)\cup V^o(D)   ] \})  ,$   $  \rad(I_{C_i}) = P_i = (C_i)$    and $ P_i $'s are minimal primes of $ I. $  	
\end{theorem}

\begin{proof}
	Given that elements of $ V^{*}(D)  $ are sinks.	
	By Lemma \ref{s.v.2}, $ I= I_{C_1}\cap \cdots \cap I_{C_s}$ be the irredundant irreducible decomposition of $ I $ where each $ I_{C_i} = ( \{x_j^{\min\{k,w(x_j)\}}~|~x_j \in L_1(C_i)\} \cup \{x_j^{\max\{k,w(x_j)\}}~|~x_j \in L_2(C_i) \cup L_3(C_i)\} ) ,$  $  \rad(I_{C_i}) = P_i = (C_i)$    and $ P_i $'s are associated primes of $ I. $	By Lemma \ref{minimal}, $C_1,\ldots,C_s $ are minimal  vertex covers of $ D $. Thus    by Lemma \ref{L3}, we have $L_3(C_i) = \phi $  for $ i=1,\ldots,s .$   For a fixed $ i ,$ if $ x\in C_i $ is a sink vertex, then  $ N_{D}^{+}(x) \cap  C_i^c = \phi, $ which implies $ x  \notin L_1(C_i)  .$ Thus $ L_2(C_i)= C_i \cap V^{*}(D) $ and   $ L_1(C_i)= C_i \setminus V^{*}(D) .$  Therefore $ I_{C_i} = ( \{ x_j^{\min\{k,  w(x_{j}) \}}~|~x_j \in C_i \setminus V^{*}(D)\} \cup \{ x_j^{\max\{k,  w(x_{j}) \}}~|~x_j \in C_i \cap V^{*}(D) \})  $.
	If $  x_j\in V^*(D)$, i.e., $x_j$ is a sink vertex, then by definition $w(x_j)  > k$, and so  $ \max\{k,  w(x_{j}) \} = w(x_{j})   $.
	If $  x_j\in V^o(D)$, i.e., $x_j$ is a source vertex, then by definition $w(x_j)  < k$, and so  $ \min\{k,  w(x_{j}) \} = w(x_{j})   $. 
	If $  x_j \notin V^{*}(D)  \cup V^o(D)$,  then by definition of $D$ $w(x_j)  = k$, and so  $ \min\{k,  w(x_{j}) \} = k   $.  Note that $ V^o(D)  \subset C_i \setminus V^{*}(D)    $. Therefore  $ I_{C_i} = ( \{ x_j^k~|~x_j \in C_i \setminus [V^{*}(D)\cup V^o(D)  ]\} \cup \{ x_j^{  w(x_{j})}~|~x_j \in C_i \cap [V^{*}(D)\cup V^o(D)  ] \})  $. Since  $ C_i $'s are minimal vertex covers of $ D $,  the $ P_i$'s are minimal primes of   $ I .$ Hence, by Lemma \ref{cooper}, we get  $ I^{(m)}   = {I_{C_1}}^{m}\cap \cdots \cap {I_{C_s}}^{m}. $   
\end{proof}

\begin{proposition}\label{sym.cor.1}
  Let $ I $ be the edge ideal of a $k-$edge weighted VEW graph $ D $ where  the elements of $ V^{*}(D)  $ are sinks with irredundant irreducible decomposition  $ I= I_{C_1}\cap \cdots \cap I_{C_s}$ where  $  \rad(I_{C_i}) = P_i = (C_i) = (x_{i_1},\ldots,x_{i_{r_i}})$ for $ i=1,\ldots,s $ and $ C_i $'s are the strong vertex covers of $D.$  Then  every minimal  generator of $ I^{(m)}$ is of the form $ (\prod x_j^{ka_j}| x_j \notin V^{*}(D)\cup V_o(D))( \prod x_j^{{w(x_j)}{a_j}}| x_j \in V^{*}(D)\cup V_o(D) ) $ for some $ a_j $'s   where  $ a_{i_1}+\cdots+a_{i_{r_i}} \geq m $ for $ i=1,\ldots,s. $

\end{proposition}

\begin{proof}
	Here each $I_{C_i}  $ is of the form $ I_{C_i} = ( \{ x_j^k~|~x_j \in C_i \setminus [V^{*}(D)\cup V^o(D)  ]\} \cup \{ x_j^{  w(x_{j})}~|~x_j \in C_i \cap [V^{*}(D)\cup V^o(D)  ] \})  $ and  $  \rad(I_{C_i}) = P_i = (C_i) = (x_{i_1},\ldots,x_{i_{r_i}}).$  By Theorem \ref{sym.lemma.2}, we have $ I^{(m)}   = {I_{C_1}}^{m}\cap \cdots \cap {I_{C_s}}^{m}. $ Let $ t =  (\prod x_j^{ka_j}| x_j \notin V^{*}(D)\cup V^o(D))( \prod x_j^{{w(x_j)}{a_j}}| x_j \in V^{*}(D)\cup V^o(D) )(\prod x_j^{b_j}| x_j \in V(D),b_j < w_j)$  for some $ a_j $'s and $ b_j $'s. Then $ t \in I^{(m)} $ if and only if $ t \in {I_{{C_i}}}^m $ for $ i=1,\ldots,s. $ This is possible if and only if there exists at least one generator $ f_i \in {I_{C_i}}^m $ such that $ f_i $ divides $ t $ for $ i=1,\ldots,s  $, which is equivalent to the condition $ a_{i_1}+\cdots+a_{i_{r_i}} \geq m $ for $ i=1,\ldots,s. $\\
	From the structure of  $ I^{(m)}   = {I_{C_1}}^{m}\cap \cdots \cap {I_{C_s}}^{m},$ it is clear that  every minimal  generator of $ I^{(m)}$ is of the form $ (\prod x_j^{ka_j}| x_j \notin V^{*}(D)\cup V^o(D))( \prod x_j^{{w(x_j)}{a_j}}| x_j \in V^{*}(D)\cup V^o(D) ) $ for some $ a_j $'s   where  $ a_{i_1}+\cdots+a_{i_{r_i}} \geq m $ for $ i=1,\ldots,s. $    
\end{proof}

Now, we relate the  symbolic powers of  edge ideal of a $k$-edge weighted VEW graph $D$ with the edge ideal of its underlying graph $G$ and show that both of them behave in a similar way, when the  elements of $V^*(D)$ are sinks.
\begin{notation} \label{phi}    
	Let D be a $k-$edge weighted VEW graph,  where  the elements of $ V^{*}(D)  $ are sinks. Here $R=k[x_1,\ldots,x_n]=$  $\displaystyle{{\bigoplus_{d=0}^{\infty}}R_d}$ is the standard graded polynomial ring. Consider the map
	\begin{align*}
		\Phi : R \longrightarrow R ~ &\mbox{where}  ~ x_j \longrightarrow x_j^k ~ \mbox{if} ~ x_j \notin V^{*}(D)\cup V^o(D)~ \\
		& \mbox{and} ~ x_j \longrightarrow x_j^{w_j}~  \mbox{if}  ~ x_j \in V^{*}(D)\cup V^o(D) .
	\end{align*}

\end{notation}
Here $ \Phi $ is an injective homomorphism of $k-$algebras.
We use this definition of $ \Phi $ for the following theorem.
\begin{theorem}\label{sym.theorem.1}
	Let D be a $k-$edge weighted VEW graph, where   the elements of   $ V^{*}(D)  $ are sinks and  $ G $ be the underlying graph of  $ D.$   Let $I$ and $\tilde{I}$ be the edge ideals of $G $ and  $D ,$ respectively. Then $ \Phi(I^m)  = \tilde{I}^m   $ and $  \Phi(I^{(m)})  = \tilde{I}^{(m)}$ for all $ m \geq 1. $ 	
\end{theorem}        

\begin{proof}
	Let $ V(G) = V(D) = \{x_1,\ldots,x_n\}. $
	Let $ C_1,\ldots,C_s $ are the strong vertex covers of $ D $ and by  Lemma \ref{minimal}, they are   minimal vertex covers of $ D $. By Remark \ref{s.v.00}, $ C_1,\ldots,C_s $ are also  minimal vertex covers of $ G. $ So by Lemma \ref{o.s.1}, the minimal primary decomposition of $ I $ is $ I = P_1 \cap \cdots \cap P_s $ where $ P_i = (C_i) =  (x_{i_1},\ldots,x_{i_{r_i}}) $ for $ i=1,\ldots,s .$ 	Also by Lemma \ref{s.v.2}, $\tilde{ I}= {\tilde{I}}_{C_1}\cap \cdots \cap {\tilde{I}}_{C_s}$ be the irredundant irreducible decomposition of $ I $  where each $ {\tilde{I}}_{C_i} = ( \{ x_j^k~|~x_j \in C_i \setminus [V^{*}(D)\cup V^o(D)  ]\} \cup \{ x_j^{w(x_j)}~|~x_j \in C_i \cap [V^{*}(D)\cup V^o(D)  ] \}) ,$    $  \rad({\tilde{I}}_{C_i}) = P_i = (C_i)$ and $ P_i $'s are minimal primes of $\tilde{I}.$ Then   $\Phi(I)  = {\tilde{I}} $ and $ \Phi(I^m)  = [\Phi(I) ]^m= {\tilde{I}^m}    $ for all $ m \geq 1. $\\
	Now, we claim  that  $ \Phi(I^{(m)})  = {\tilde{I}^{(m)}} .$   By Lemma \ref{o.s.1}, $ I^{(m) } = P_1^{m} \cap \cdots \cap P_s^{m} $ and	by Theorem \ref{sym.lemma.2}, we have $ {\tilde{I}}^{(m)}   = {{\tilde{I}}_{C_1}}^{m}\cap \cdots \cap {{\tilde{I}}_{C_s}}^{m} .$  Note that $\Phi(P_i)  = {\tilde{I}}_{C_i} $ for $ i=1,\ldots,s .$  
	\vspace*{0.2cm}\\
	Let $ q $ be a minimal generator of $ \Phi(I^{(m)}) .$ Then there exists $ p \in I^{(m)}$ such that $ q = \Phi(p) .$ Since $ p \in I^{(m)} = P_1^{m} \cap \cdots \cap P_s^{m}  ,$ then $p \in P_i^{m} $  for each $ i=1,\ldots,s$  which implies that   $ \Phi(p) \in \Phi({P_i}^m)  = [\Phi(P_i) ]^m= {\tilde{I}_{C_i}^m} .$ Thus $ q = \Phi(p)  \in {{\tilde{I}}_{C_1}}^{m}\cap \cdots \cap {{\tilde{I}}_{C_s}}^{m}  = {\tilde{I}}^{(m)}.$ Therefore $ \Phi(I^{(m)})    \subseteq  {\tilde{I}^{(m)}} .$
	\vspace*{0.2cm}\\   
	Let $ q $ be  a  minimal generator of $ {\tilde{I}}^{(m)} .$ Then by Proposition \ref{sym.cor.1},  we have $   q=  (\prod x_j^{ka_j}| x_j \notin V^{*}(D)\cup V^o(D))( \prod x_j^{{w(x_j)}{a_j}}| x_j \in V^{*}(D)\cup V^o(D) )  $ for some $ n$-tuple $ (a_1,\ldots,a_n) $  where  $ a_{i_1}+\cdots+a_{i_{r_i}} \geq m $ for $ i=1,\ldots,s. $ By taking  $ p=x_1^{a_1}\cdots x_n^{a_n},$ we see that  $ \Phi(p) = q  $ and by Lemma    \ref{o.s.2}, $ p \in I^{(m)}$ since   $ a_{i_1}+\cdots+a_{i_{r_i}} \geq m $  for $ i=1,\ldots,s $. Thus $ q=\Phi(p) \in  \Phi(I^{(m)}) .$ Therefore $ {\tilde{I}^{(m)}}   \subseteq  \Phi(I^{(m)})  .$ Hence  $ \Phi(I^{(m)})   =  {\tilde{I}^{(m)}}      $    for all $ m \geq 1. $         
\end{proof}

\begin{proposition}\label{sdefect}
	Let D be a $k-$edge weighted VEW graph, where   the elements of   $ V^{*}(D)  $ are sinks and  $ G $ be the underlying graph of  $ D.$   Let $I$ and $\tilde{I}$ be the edge ideals of $G $ and  $D ,$ respectively.  Then  for each $m \geq 1,$ $$\sdefect({I},m) = \sdefect(\tilde{I},m).$$     
\end{proposition}

\begin{proof}
	Fix any $m \geq 1.$ Let $X = \mathcal{G}({I}^{(m)}) \setminus {I}^m$ and $X^{\prime} = \mathcal{G}(\tilde{I}^{(m)}) \setminus \tilde{I}^m$.
	First we claim that $\Phi(  X ) \subseteq X^{\prime}.$
	
	Suppose $ p $ 
	$\in  \mathcal{G}({I}^{(m)}) \setminus {I}^m $.
	By  Lemma    \ref{o.s.2},, we can write
	$\displaystyle{ p = x_1^{a_1}\cdots x_n^{a_n} }$
 for some $ n$-tuple $ (a_1,\ldots,a_n) $  where  $ a_{1}+\cdots+a_n \geq m $. By Theorem \ref{sym.theorem.1}, $ \Phi(p) = \displaystyle{   (\prod x_j^{ka_j}| x_j \notin V^{*}(D)\cup V^o(D))}\\\displaystyle{( \prod x_j^{{w(x_j)}{a_j}}| x_j \in V^{*}(D)\cup V^o(D) )} \in {\tilde{I}}^{(m)}$. Let $q = \Phi(p).$ Suppose $q \notin $  $ \mathcal{G}({\tilde{I}}^{(m)})  $. Then $q$ must be multiple of some element of $ \mathcal{G}({\tilde{I}}^{(m)})$ (say $q^{\prime}$). By Theorem \ref{sym.theorem.1}, we can write $ q^{\prime}=$$\displaystyle{ (\prod x_j^{ka_j^{\prime}}| x_j \notin V^{*}(D)\cup V^o(D))( \prod x_j^{{w(x_j)}{{a_{j}}^{\prime}}}| x_j \in V^{*}(D)\cup V^o(D) )      }$  where  each $   {{a_{j}}^{\prime}} \leq a_j $ and at least one $   {{a_{j}}^{\prime}} < a_j $.
	Let $\displaystyle{ p^{\prime} =     x_1^{a_1^{\prime}}\cdots x_n^{a_n^{\prime}} }$. By Theorem \ref{sym.theorem.1}, we get that ${\tilde{I}}^{(m)} = \Phi({I}^{(m)})$. Since $ \Phi(p^{\prime}) = q^{\prime} \in {\tilde{I}}^{(m)} = \Phi({I}^{(m)})$ and $ \Phi $ is an injective, $p^{\prime} \in   {I}^{(m)}$. Thus $ p $ 
	is  multiple of $p^{\prime}\in  {I}^{(m)},$ which is a contradiction  because $p \in  \mathcal{G}({I}^{(s)})  $. Therefore $q \in \mathcal{G}(\tilde{I}^{(m)})$. Since $ p $ 
	$\notin   {I}^m ,$ we can   see that $ q $ 
	$\notin   {\tilde{I}}^m$. So $ q $ 
	$\in  \mathcal{G}({\tilde{I}}^{(m)}) \setminus   {I}^m $ and hence $\Phi(  X ) \subseteq X^{\prime}.$

	Now consider the map $	\Phi|_{X} : X \longrightarrow X^{\prime}. $ It is enough to show $\Phi|_{X}$ is bijective.
	We know $\Phi|_{X}$ is injective.  
	Suppose $ g \in  \mathcal{G}({\tilde{I}}^{(m)}) \setminus {\tilde{I}}^m $. Then by   Theorem \ref{sym.theorem.1}, there exists $ f \in  \mathcal{G}({I}^{(m)}) \setminus {I}^m $ such that $ \Phi|_{X}(f) = g.$   Thus $\Phi|_{X}$ is surjective and hence $\Phi|_{X}$  is bijective.  
\end{proof}

\begin{corollary}\label{cor2}  
	Let $D$ be a  $k-$edge weighted VEW graph $ D $, where the elements of   $~V^{*}(D)$ are sinks and its  underlying graph is $G$.  Then      $ {{I(G)}}^{(m)} = {{I(G)}}^m $  if and only if $ {I(D)}^{(m)} = {I(D)}^m $   for each $m \geq 1.$    	
\end{corollary}

\begin{proof}  
  Let $I = I(G)$  and   $ \tilde{I}  = I(D)  $.  By Proposition \ref{sdefect}, $ \sdefect(I,m)=0$ if and only if $\sdefect(\tilde{I},m) =0$  for each $m \geq 1.$ Hence the proof follows.  
\end{proof}

\begin{corollary}\label{cor3} 
	Let $D$ be  a  $k-$edge weighted VEW graph,  where the elements of   $~V^{*}(D)$ are sinks and its underlying graph is $G$. Then   $G$ is bipartite if and only if $ {{I(D)}^{(m)}} = {{I(D)}^{m}} $ for all $ m \geq 1 $.    	
\end{corollary}  

\begin{proof}
	
	By \cite[Theorem 5.9]{simis}, $G$ is bipartite if and only if $ {{I(G)}^{(m)}} = {{I(G)}^{m}} $ for all $ m \geq 1 $. Then the proof follows from  Corollary \ref{cor2}.  		       
\end{proof}

\begin{definition}
A $k-$edge weighted VEW graph $D$ is called $k-$vertex weighted $k-$edge weighted VEW graph if weight of each vertex of $D$ equals to $k$.  
	
\end{definition}

\begin{corollary}\label{cor5} 
	Let $D$ be  a  $k-$vertex weighted  $k-$edge weighted VEW graph  and its underlying graph is $G$.  Then   $ {{I(G)}}^{(m)} = {{I(G)}}^m $ if and only if $ {{I(D)}^{(m)}} = {{I(D)}^{m}} $ for each $ m \geq 1 $.    	
\end{corollary}  

\begin{proof}
	
	Here $V^*(D) = \phi$.   Hence the proof follows from  Corollary \ref{cor2}.  		       
\end{proof}

\begin{corollary}\label{cor4} 
	Let $D$ be  a  $k-$vertex weighted  $k-$edge weighted VEW graph  and its underlying graph is $G$. Then   $G$ is bipartite if and only if $ {{I(D)}^{(m)}} = {{I(D)}^{m}} $ for each $ m \geq 1 $.    	
\end{corollary}  

\begin{proof}
	
Note that $V^*(D) = \phi$.   Hence the proof follows from  Corollary \ref{cor3}.  		       
\end{proof}

\section{Building blocks of Symbolic powers of $k-$edge weighted VEW graphs}

In this section,  we give one method to find all the minimal generators of $ I_{\subseteq C} $,  where   $ C $ is any  maximal strong vertex cover of a $k-$edge weighted VEW graph $D$.

Let	$ C $ be a vertex cover of $D$. We call that a vertex  $ x \in {L_3{(C)}}$ satisfies the SVC condition on $C$ if and only if $N_D^{-}(x) \cap V^*(D) \cap [{L_2{(C)}} \cup   {L_3{(C)}} ] \neq \phi.$  	By Remark \ref{rem-3.9},  $ C $   is strong if and only if  each $ x \in L_3(C)$  satisfies the SVC condition on $C$.

Now, we give some  lemmas, that are  useful to prove our main results.

\begin{lemma}\label{svc1}
	Let $ D $ be  a  $k-$edge weighted VEW graph. Let $C_1$  and  $C_2$ be two vertex covers of $D  $ such that $C_1  \subset  C_2$. If $x \in L_3{(C_1)}$ satisfies the SVC condition on $C_1$, then  $x \in L_3{(C_2)}$ and it satisfies  the    SVC condition on $C_2$.        	
\end{lemma}

\begin{proof}
	Let  $x \in L_3{(C_1)}$. Then by Lemma \ref{L3}, we have $x \in L_3{(C_2)}$. Given that $ x \in {L_3{(C_1)}}$ satisfies the SVC condition on $C_1$. That means there exists  $y \in  N_D^{-}(x) \cap V^*(D) \cap [{L_2{(C_1)}} \cup   {L_3{(C_1)}} ] .$ Here $y \notin  {L_1{(C_1)}}$ implies $N_D^{+}(y) \cap  C_1^c = \phi $. Since   $C_1  \subset  C_2$, we have  $N_D^{+}(y) \cap  C_2^c = \phi $ and so   $y \notin  {L_1{(C_2)}}$. Then  $y \in  N_D^{-}(x) \cap V^*(D) \cap [{L_2{(C_2)}} \cup   {L_3{(C_2)}} ] .$  Hence  $x$ satisfies the SVC condition on $C_2$.   	
\end{proof}

\begin{lemma}\label{svc2}
	Let $ D $ be  a  $k-$edge weighted VEW graph. Let $C$ be a  vertex cover of $D.$ Then there exists a strong vertex cover $C^{\prime} \subseteq C$  of $D$ such that there is no strong vertex cover $C^{\prime\prime}  \subseteq C$ of $D$ with $C^{\prime}  \subsetneq C^{\prime\prime}$.     	
\end{lemma}

\begin{proof}
	Let $C$ be a  vertex cover of $D$. Let $J $ $\subseteq {L_3{(C)}}$ be the set of vertices which does not satisfy the SVC condition on $C$.
	If $J= \phi $, then we take  $C^{\prime} = C$. Now we assume that $J  \neq \phi $. Let $J = \{x_{l_1},\ldots,x_{l_r}\}$. Choose one element $x_{j_1} \in J  \cap {L_3{(C)}}$ and set $C_1= C \setminus \{x_{j_1}\}$. By Remark \ref{L3}, $N_D[x_{j_1}] \subseteq C$ and  so $C_1$ is a vertex cover of $D$. Now, we suppose that there are vertex
	covers $C_0,\ldots,C_s$ such that $C_i= C_{i-1} \setminus \{x_{j_i}\}$ and $x_{j_i} \in J  \cap {L_3{(C_{i-1})}}   $ for $i=1,\ldots,s$, where $C_0 = C$ and we give the following recursively process: If $ J  \cap {L_3{(C_{i-1})}} = \phi,$ then we take $C^{\prime} = C_{i-1}$. Since $|V(D)|$ is finite, the process is finite. Hence there exists $m  \leq   r$ such that $ J  \cap {L_3{(C_{m})}} = \phi.$ Then we take $C^{\prime} = C_{m} = C \setminus \{x_{j_1},\ldots, x_{j_m} \} $, where $ \{x_{j_1},\ldots, x_{j_m} \}  \subseteq J$.
	\vspace*{0.2cm}\\
	Now we prove that $C^{\prime}$ is strong. Let $x_{p} \in {L_3{(C^{\prime})}}  $.
	By Lemma \ref{L3},  $x_{p} \in {L_3{(C)}}  $   because   $C^{\prime}  \subseteq C$.  Since  $ J  \cap {L_3{(C^{\prime})}} = \phi$, we have $x_{p} \notin J  $. 
	That means $x_{p} $  satisfies the SVC condition on $C$. Thus there is some  $y_{p} \in N_D^{-}(x_{p}) \cap V^*(D) \cap [{L_2{(C)}} \cup   {L_3{(C)}} ].$  Note that  $y_{p} \notin  L_1{(C)}.$   Suppose $y_{p} \in  L_1{(C^{\prime})}.$ That means  $x_{j_i} \in  N_D^{+}(y_{p})  \cap {C^{\prime}}^c   $ for some $i  \in [m]$. Now  $y_{p} \in N_D^{-}(x_{j_i}) \cap V^*(D) \cap [{L_2{(C)}} \cup   {L_3{(C)}} ]$ and so $x_{j_i} \in {L_3{(C)}}  $  satisfies the SVC condition on $C$, which is a contradiction. Therefore $y_{p} \notin  L_1{(C^{\prime})}$ and  $y_{p} \in N_D^{-}(x_{p}) \cap V^*(D) \cap [{L_2{(C^{\prime})}} \cup   {L_3{(C^{\prime})}} ]$, i.e., 
	$x_{p} \in {L_3{(C^{\prime})}}  $  satisfies the SVC condition on $C^{\prime}$. Hence $C^{\prime}$ is strong.
	\vspace*{0.1cm}\\
	Suppose  there exists a strong vertex cover $C^{\prime\prime}  \subseteq C$  such that $C^{\prime}  \subsetneq C^{\prime\prime}$. This implies  
	$x_{j_i}  \in     C^{\prime\prime}$ for some $i \in [m]$.  Since $x_{j_i} \notin C^{\prime}  $, we have $N_D(x_{j_i}) \subset C^{\prime}  $.
	By Lemma \ref{L3},  $x_{j_i} \in {L_3{(C^{\prime\prime})}}  $  and  it  satisfies the SVC condition on $C^{\prime\prime}$ because $C^{\prime\prime}$ is strong.  By Lemma \ref{svc1},  $x_{j_i} \in {L_3{(C)}}  $ and it   satisfies the SVC condition on $C$, which is a contradiction.  Hence the proof follows.  
\end{proof}    

\begin{lemma}\label{svc5}
	Let $ D $ be  a  $k-$edge weighted VEW graph. Let $C$ be a  vertex cover of $D$. Then there exists a strong vertex cover $C^{\prime} \subseteq C$  of $D$, where  $x \notin  L_1(C)$ with $w(x)  \neq k$  implies $x \notin   L_1(C^{\prime}) $.           	
\end{lemma}

\begin{proof}
	By Lemma \ref{svc2}, there exists a strong
	vertex cover $C^{\prime} \subset C$ of $D$    whose each element of $  C \setminus  C^{\prime}$ does not satisfy the
	SVC condition on $ C $.	We may assume that $C^{\prime} = C \setminus \{x_{1},\ldots, x_{m} \} $.  Let  $x \notin  L_1(C)$ with $w(x)  \neq k$.     Suppose $x \in  L_1(C^{\prime}) $. That means  $x_{j} \in  N_D^{+}(x)  \cap {C^{\prime}}^c   $  for some $j  \in [m]$. Then  $x \in N_D^{-}(x_{j}) \cap V^*(D) \cap [{L_2{(C)}} \cup   {L_3{(C)}} ]$ and so $x_{j} \in {L_3{(C)}}  $  satisfies the SVC condition on $C$, which is a contradiction. Hence $x \notin   L_1(C^{\prime}) $.
\end{proof}

\begin{corollary}\label{svc3}
	Let $ D $ be  a  $k-$edge weighted VEW graph. Let $C$ be a  vertex cover of $D$ with $x \notin  L_3(C) $. Then there exists a strong vertex cover $C^{\prime} \subseteq C$  of $D$ such that $x \in C^{\prime}$.               	
\end{corollary}

\begin{proof}
	By Lemma \ref{svc2},  there exists a strong vertex cover $C^{\prime} \subseteq C$  of $D$.
	By Lemma \ref{L3}, $N_D(x)  \nsubseteq  C$  and so $N_D(x)  \nsubseteq  C^{\prime}$.  Since  $C^{\prime}  $  is a  vertex cover  of $D$,  we have  $x \in  C^{\prime}$.    
\end{proof}

 Now, we are ready for the
main result of this section which describes the minimal generators of $ I_{\subseteq C} $ for a
maximal strong vertex cover $ C $.

\begin{theorem}\label{minimalgenerator}
	Let $ D $ be a $k-$edge weighted VEW graph on the vertex set $\{x_1,\ldots,x_n\}$. Let $I = I(D)$.  Let $ C $ be a  maximal strong vertex cover of $D$. Then
	$ I_{\subseteq C}  = (x_i^{\min\{k,w(x_i)\}}~|~x_i \in L_1(C))  + (x_i^{\max\{k,w(x_i)\}} ~|~ x_i \in  L_2(C)     ) + (x_i^{\min\{k,w(x_i)\}}x_j^{\max\{k,w(x_j)\}} ~|~ (x_i,x_j) \in E(D),~ x_i \in 
	L_2(C) \cup 	L_3(C) ~\mbox{and}~ x_j \in 
	L_3(C)  )   $.

\end{theorem}

\begin{proof}  
	Suppose $x_i \in L_1(C)$.  Then for any strong vertex cover $C^{\prime} \subseteq C,$ $ N_D^+ (x_i) \cap {C^{\prime}}^c \neq        \phi $, $x_i \in L_1(C^{\prime})$      and so $x_i^{\min\{k,w(x_i)\}} \in \mathcal{G}(I_{C^{\prime}}).$ Thus $x_i^{\min\{k,w(x_i)\}} \in \mathcal{G}(I_{\subseteq C}).$  Hence  each element of $ \{x_i^{\min\{k,w(x_i)\}}~|~x_i \in L_1(C)    \} $  is a minimal generator of $I_{\subseteq C}$.
	\vspace*{0.2cm}\\
	Suppose $x_i \in L_2(C)$.
	Then for any strong vertex cover $C^{\prime} \subseteq C,$ $ N_D^- (x_i) \cap {C^{\prime}}^c \neq        \phi $, $x_i \in L_1(C^{\prime})\cup L_2(C^{\prime})$  and so $x_i^{\max\{k,w(x_i)\}} \in \mathcal{G}(I_{C^{\prime}}).$ Since $ x_i^{\max\{k,w(x_i)\}} \in \mathcal{G}(I_{C})  $, we have $x_i^{\max\{k,w(x_i)\}} \in \mathcal{G}(I_{\subseteq C}).$ Hence each element of the set $ \{x_i^{\max\{k,w(x_i)\}} ~|~ x_i \in  L_2(C)        \} $  is a minimal generator of $I_{\subseteq C}$.
	If $w(x_i) = k$, then  $ x_i^{\max\{k,w(x_i)\}} = x_i^k  $  is the   only minimal generator of $I_{\subseteq C}$, which  involves  $x_i$.
	\vspace*{0.2cm}\\
	Assume that $w(x_i) \neq k$.

	Suppose $(x_i,x_j)  \in E(D)$ where $x_j \in L_3(C)$. By Lemma \ref{L3}, $N_D[x_j] \subseteq C$ and so $C_1  =  C \setminus \{x_j\}$  is a vertex cover of $D$.  By Lemma \ref{L3}, $x_i  \notin  L_3(C_1)$    and hence by  Corollary \ref{svc3}, there exists a strong vertex cover $C^{\prime} \subseteq C_1$ 
	such that $ x_i \in C^{\prime}.$ Here  $x_{j} \in  N_D^{+}(x_i)  \cap {C^{\prime}}^c   $. Thus $x_i \in L_1(C^{\prime})$ and so $x_i^{\min\{k,w(x_i)\}} \in \mathcal{G}(I_{C^{\prime} })$. Note that $x_i^{\min\{k,w(x_i)\}} \notin  I_{C} $,  $x_j^{\max\{k,w(x_j)\}} \in \mathcal{G}(I_{C})$  and  $x_j^{\max\{k,w(x_j)\}}  \notin     I_{C^{\prime} }$.
	Then $x_i^{\min\{k,w(x_i)\}}x_j^{\max\{k,w(x_j)\}} \in \mathcal{G}(I_{C} \cap I_{C^{\prime} }).$ By Lemma \ref{edge}, for any  strong vertex cover $C^{\prime\prime} \subseteq C$,   $x_i^{\min\{k,w(x_i)\}}x_j^{\max\{k,w(x_j)\}} \in I_{C^{\prime\prime} }$ and hence  $x_i^{\min\{k,w(x_i)\}}x_j^{\max\{k,w(x_j)\}} \in \mathcal{G}(I_{\subseteq C}).$
	\vspace*{0.1cm}\\
	If  $w(x_j) \neq k$, we have $x_i^{\min\{k,w(x_i)\}}x_j^{\min\{k,w(x_j)\}} \notin I_{\subseteq C}$ and so $ x_i^{\min\{k,w(x_i)\}}x_j^{\max\{k,w(x_j)\}} $  is the only minimal generator of $I_{\subseteq C}$, which  involves both $x_i$ and $x_j$.  If $w(x_j) = k$, $ x_i^{\min\{k,w(x_i)\}}x_j^k $  is the only minimal generator of $I_{\subseteq C}$, which  involves both $x_i$ and $x_j$.
    \vspace*{0.2cm}\\
	Suppose $x_i \in L_3(C)$. Suppose $(x_i,x_j)  \in E(D)$ where $x_j \in L_3(C)$.
	By the previous argument, $C_1  =  C \setminus \{x_j\}$  and   $C_2  =  C \setminus \{x_i\}$  are  vertex covers of $D$.     By Lemma \ref{L3}, $x_i  \notin  L_3(C_1)$. Thus by Corollary \ref{svc3}, there exists a strong vertex cover $C^{\prime} \subseteq C_1$ 
	such that $ x_i \in C^{\prime}.$ Here  
	$x_{j} \in  N_D^{+}(x_i)  \cap {C^{\prime}}^c   $ and so $x_i \in L_1(C^{\prime})$. Thus $x_i^{\min\{k,w(x_i)\}} \in \mathcal{G}(I_{C^{\prime} })$. 
	By Lemma \ref{L3}, $  N_D(x_j)  \subset  C$.  Since $(x_i,x_j)  \in E(D)$, we have $ N_D^+ (x_j) \cap  {C_2}^c  =  \phi$ and $x_i \in N_D^- (x_j) \cap  {C_2}^c$. Then   $x_j \in L_2(C_2)$ and so $x_j \notin   L_3(C_2)  $. By Corollary \ref{svc3}, there exists a strong vertex cover $C^{\prime\prime} \subseteq C_2$  such that $ x_j \in C^{\prime\prime}$. If $w(x_j) = k$,  then
	$x_j^k \in \mathcal{G}(I_{C^{\prime\prime} })$.    
	If $w(x_j) \neq k$,  by Lemma \ref{svc5}, we get $x_j \notin L_1(C^{\prime\prime})$ and so  
	$x_j^{\max\{k,w(x_j)\}} \in \mathcal{G}(I_{C^{\prime\prime} })$.  In both cases $x_j^{\max\{k,w(x_j)\}} \in \mathcal{G}(I_{C^{\prime\prime} })$. Note that $x_i^{\min\{k,w(x_i)\}} \in \mathcal{G}(I_{C^{\prime} }),$ $x_i^{\min\{k,w(x_i)\}} \notin  I_{C^{\prime\prime} } $  and  $x_j^{\max\{k,w(x_j)\}}  \notin     I_{C^{\prime} }$.    Then  $x_i^{\min\{k,w(x_i)\}}x_j^{\max\{k,w(x_j)\}} \in \mathcal{G}(I_{C^{\prime} } \cap I_{C^{\prime\prime} }).$
	By Lemma \ref{edge}, for any  strong vertex cover $C^{\prime\prime\prime} \subseteq C$,   $x_i^{\min\{k,w(x_i)\}}x_j^{\max\{k,w(x_j)\}} \in I_{C^{\prime\prime\prime}}$ and hence  $x_i^{\min\{k,w(x_i)\}}x_j^{\max\{k,w(x_j)\}} \in \mathcal{G}(I_{\subseteq C}).$
	Notice that there is no other   minimal generator of $I_{\subseteq C}$, which  involves both $x_i$ and $x_j$.
	
	Hence  
	$  (x_i^{\min\{k,w(x_i)\}}~|~x_i \in L_1(C))  + (x_i^{\max\{k,w(x_i)\}} ~|~ x_i \in  L_2(C)     ) + (x_i^{\min\{k,w(x_i)\}}x_j^{\max\{k,w(x_j)\}} ~|~\\ (x_i,x_j) \in E(D),~ x_i \in 
	L_2(C) \cup 	L_3(C) ~\mbox{and}~ x_j \in 
	L_3(C)  )   \subseteq  I_{\subseteq C}   $.
	\vspace*{0.2cm}\\
	To complete the proof, it is enough to prove the following two statements:
	
	$ (1) $ There  is no minimal generator  of  $I_{\subseteq C}$,  which  involves more than two vertices.	
	
	$ (2) $ There  is no minimal generator  of  $I_{\subseteq C}$,  which  involves  two non-adjacent vertices.

	$ (1) $  Suppose there  exists a minimal generator $f$ of $I_{\subseteq C}$,  which  involves more than two vertices.  Since $f$ is   minimal, we can assume that no element of $\supp(f)$ $\in$ $L_1(C) \cup L_2(C)$   with  weight $k$.        
	Let $f=x_1^{a_1} \cdots x_r^{a_r} y_1^{b_1} \cdots y_s^{b_s} z_1^{c_1} \cdots z_t^{c_t}$ where $\{x_1,\ldots,x_r\} \subseteq L_2(C)$,  $\{y_1,\ldots,y_s,z_1,\ldots,z_t \} \subseteq L_3(C)$, $a_i = {\min\{k,w(x_i)\}} $  or $ {\max\{k,w(x_i)\}}  $  for $1 \leq i \leq r$, $b_i = {\min\{k,w(y_i)\}}$ or $ {\max\{k,w(y_i)\}} $  for $1 \leq i \leq s$, $c_i = {\min\{k,w(z_i)\}} $ or $ {\max\{k,w(z_i)\}} $  for $1 \leq i \leq t$  and $r+s+t \geq 3$.
	Without loss of generality we can assume that  $b_i = {\min\{k,w(y_i)\}}$ with $w{(y_i)} \neq k$   for $1 \leq i \leq s$  and  $c_i = {\max\{k,w(z_i)\}}$ for $1 \leq i \leq t$. By our assumption   $w_{x_i} \neq k$ and    so $x_i^{{\max\{k,w(x_i)\}}} \in \mathcal{G}(I_{\subseteq C})$  for $1 \leq i \leq r$. Since $f$ is minimal,  $a_i = {\min\{k,w(x_i)\}}$  for $1 \leq i \leq r$. Hence $f=x_1^{\min\{k,w(x_1)\}}\cdots x_r^{\min\{k,w(x_r)\}} y_1^{\min\{k,w(y_1)\}}\cdots y_s^{\min\{k,w(y_s)\}} z_1^{\max\{k,w(z_1)\}} \cdots z_t^{\max\{k,w(z_t)\}}$. If $t=0,$ $f \notin I_C$,  which is a contradiction.  Now we assume $t  \neq    0.$ 
	If two  $z_i$'s (say $z_k$ and $z_l$) are adjacent,  $z_k^{\min\{k,w(z_k)\}}z_l^{\max\{k,w(z_l)\}}$ or  $z_l^{\min\{k,w(z_l)\}}z_k^{\max\{k,w(z_k)\}} \in \mathcal{G}(I_{\subseteq C})$ and so  $f$ is not minimal. Therefore no two $z_i$'s are adjacent. By Lemma \ref{L3}, $N_D[z_i] \subset C$  for $1 \leq i \leq t$. Thus $C_1 = C \setminus \{z_1,\ldots,z_t\}$ is a vertex cover of $D$. If  $x_i \in L_1(C_1)$ for some $i \in [r]$, that means there  exists some  $  z_j \in N_D^+ (x_i) \cap {C_1}^c.$ Since $(x_i,z_j) \in E(D)$, by Lemma \ref{edge}, we have $x_i^{\min\{k,w(x_i)\}}z_j^{\max\{k,w(z_j)\}} \in \mathcal{G}(I_{\subseteq C})$ and it contradicts the fact that, $f$ is minimal. By the similar argument, if  $y_i \in L_1(C_1)$ for some $i \in [s]$,  we get a contradiction. Therefore each of $x_i$  and   $y_i \notin L_1(C_1)$.  By Lemma \ref{svc5}, there exists  a strong vertex cover $C^{\prime} \subseteq C_1 $, where each of $x_i$  and $y_i \notin L_1(C^{\prime})$. So $I_{{C^{\prime}}} = (x_1^{\max\{k,w(x_1)\}},\ldots, x_r^{\max\{k,w(x_r)\}}, y_1^{\max\{k,w(y_1)\}},\ldots,   y_s^{\max\{k,w(y_s)\}}  )$. Notice that $f \notin I_{C^{\prime}}$, which is a contradiction. Hence, there does not  exist any minimal generator of $I_{\subseteq C}$, which involves more than two vertices.
	
	$(2)$ By the similar argument as in $(1)$,  we can show that  there is  no minimal generator  of $I_{\subseteq C}$, which involves    two  non-adjacent vertices of $D$.      
\end{proof}

%
%
%
%
%
%
%
%
%

Next we see  some  applications of the above theorem.

\begin{definition}
	A rooted tree is
	an oriented tree in which all edges are oriented  away from  the root.
\end{definition}
\begin{example} 
	Consider the  $k-$edge weighted VEW rooted  tree $D$ with degree of root is $1$, 	
	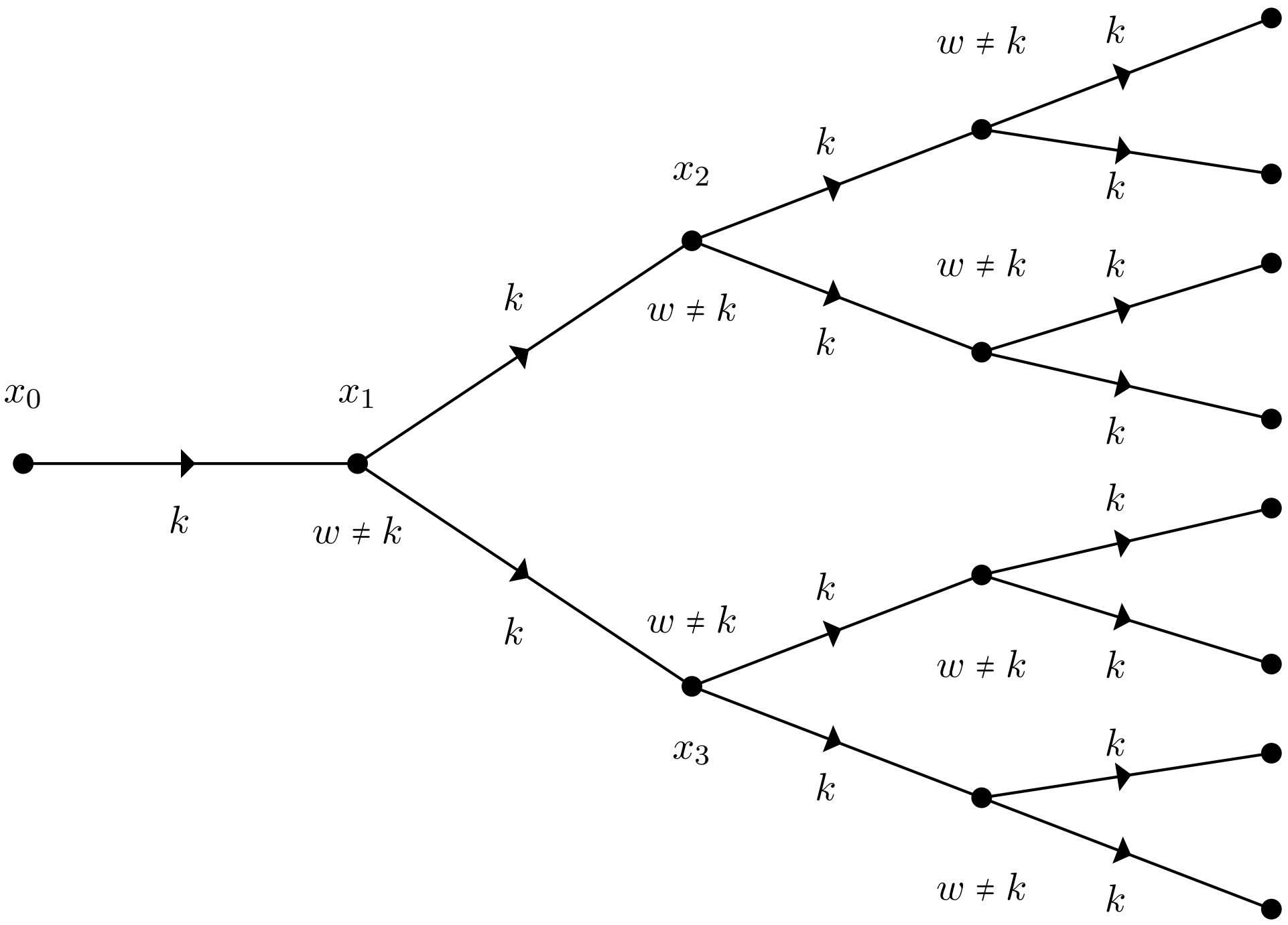
\begin{figure}[!ht]
		\begin{tikzpicture}[scale=2.2]
			\begin{scope}[ thick, every node/.style={sloped,allow upside down}] 
				\definecolor{ultramarine}{rgb}{0.07, 0.04, 0.56} 
				\definecolor{zaffre}{rgb}{0.0, 0.08, 0.66}
				
				\draw [fill, black](-1,0) --node {\midarrow}(0.5,0);  
				\draw [fill, black](0.5,0) --node {\midarrow}(2,1);
				\draw [fill, black](0.5,0) --node {\midarrow}(2,-1);	
				\draw [fill, black](2,1) --node {\midarrow}(3.3,1.5);
				\draw [fill, black](2,1) --node {\midarrow}(3.3,0.5);
				\draw [fill, black](2,-1) --node {\midarrow}(3.3,-1.5);
				\draw [fill, black](2,-1) --node {\midarrow}(3.3,-0.5);

				\draw [fill, black](3.3,1.5) --node {\midarrow}(4.6,2);
				\draw [fill, black](3.3,1.5) --node {\midarrow}(4.6,1.3);   
				\draw [fill, black](3.3,0.5) --node {\midarrow}(4.6,0.9);
				\draw [fill, black](3.3,0.5) --node {\midarrow}(4.6,0.2);
				
				\draw [fill, black](3.3,-1.5) --node {\midarrow}(4.6,-2);
				\draw [fill, black](3.3,-1.5) --node {\midarrow}(4.6,-1.3);   
				\draw [fill, black](3.3,-0.5) --node {\midarrow}(4.6,-0.9);
				\draw [fill, black](3.3,-0.5) --node {\midarrow}(4.6,-0.2);

				\draw[fill] [fill] (-1,0) circle [radius=0.04];
				\draw[fill] [fill] (0.5,0) circle [radius=0.04];
				\draw[fill] [fill] (2,1) circle [radius=0.04];
				\draw[fill] [fill] (2,-1) circle [radius=0.04];
				\draw[fill] [fill] (3.3,1.5) circle [radius=0.04];
				\draw[fill] [fill] (3.3,0.5) circle [radius=0.04];
				\draw[fill] [fill] (3.3,-1.5) circle [radius=0.04];
				\draw[fill] [fill] (3.3,-0.5) circle [radius=0.04];

				\draw[fill] [fill] (4.6,2) circle [radius=0.04];
				\draw[fill] [fill] (4.6,1.3) circle [radius=0.04];
				\draw[fill] [fill] (4.6,0.9) circle [radius=0.04];
				\draw[fill] [fill] (4.6,0.2) circle [radius=0.04];
				\draw[fill] [fill] (4.6,-2) circle [radius=0.04];
				\draw[fill] [fill] (4.6,-1.3) circle [radius=0.04];
				\draw[fill] [fill] (4.6,-0.9) circle [radius=0.04];
				\draw[fill] [fill] (4.6,-0.2) circle [radius=0.04];  
				
				%
				\node at (-1,0.3) {$x_0$};
				\node at (0.5,0.3) {$x_1$};
				\node at (2,1.3) {$x_{2}$};  
				\node at (2,-1.3) {$x_{3}$};
				
				\node at (0.5,-0.3) {$w \neq k$};
				\node at (2,0.7) {$w  \neq  k$};  
				\node at (2,-0.7) {$w \neq k$};    				
				
				\node at (3.3,1.9) {$w  \neq  k$};  
				\node at (3.3,0.9) {$w \neq k$};				
				\node at (3.3,-1.9) {$w  \neq  k$};  
				\node at (3.3,-0.9) {$w \neq k$};

		\node at (-0.3,-0.25) {$k$};			
			
		\node at (1.2,0.75) {$k$};
		
		\node at (1.2,-0.75) {$k$};
		
		\node at (2.6,0.55) {$k$};
		
		\node at (2.6,1.45) {$k$};
		
		\node at (2.6,-0.55) {$k$};
		
		\node at (2.6,-1.45) {$k$};
		
		\node at (3.9,1.95) {$k$};
		
	    \node at (3.9,1.25) {$k$};
	
		\node at (3.9,0.9) {$k$};
		
		\node at (3.9,0.15) {$k$};
		
		\node at (3.9,-1.95) {$k$};
		
		\node at (3.9,-1.25) {$k$};
		
		\node at (3.9,-0.9) {$k$};
		
		\node at (3.9,-0.15) {$k$};

				

			\end{scope}
		\end{tikzpicture}
		\caption{A $k-$edge weighted VEW  rooted  tree  $D$}\label{fig.1}
	\end{figure}
	as in  Figure \ref{fig.1}. Let $I=I(D)$. Note that $C = V(D) \setminus  \{x_0\}$ is a   vertex  cover of $D$. Here $ L_1(C) = \phi$, $ L_2(C) = \{x_1\}$ and  $ L_3(C) = V(D) \setminus  \{x_0,x_1\}$.  By the definition of $D$,  we can see that each element of $ L_3(C) $ satisfies the SVC condition on $C$  and so $C$ is  strong in $D$.  Notice that $ V(D) $ is a   vertex  cover of $D$ and  $ L_3(V(D)) = V(D) $.  Since $N_D^-(x_0) = \phi$, $x_0$ does not satisfy the SVC condition on $V(D)$. Therefore $V(D)$ is not    strong in $D$.    Hence  $C$ is  maximal.  Let $D_1 = D \setminus \{x_0\}$.  Then by  Theorem \ref{minimalgenerator},   we have   $\displaystyle{I_{\subseteq C}   = (x_1^{\max\{k,w(x_1)\}})+I(D_1)}$.	
\end{example}

\begin{remark}
	For any $k-$edge weighted VEW graph, if we know  all the maximal strong vertex covers, then by the Theorem \ref{minimalgenerator} and Lemma \ref{cooper}, we can find the symbolic powers of its edge ideal.

\end{remark}


In the computation of symbolic powers of edge ideals of  $k-$edge weighted VEW graphs,  we always need to know all the maximal strong vertex covers. In this section, we  give a new technique to find all the maximal strong vertex covers of a particular class of $k-$edge weighted VEW  graphs. Finally, we show the  equality of ordinary and symbolic powers of edge ideals of certain class of $k-$edge weighted VEW rooted trees.

%
%
%
%
%

\begin{lemma}\label{maximal}
	Let $ D $ be  a  $k-$edge weighted VEW  graph  such  that $  I(D) \subseteq (x_{i_1}^{{a_1}},\ldots,x_{i_s}^{{a_s}})$, where   $a_j= \max\{k,w(x_{i_j})\}$ (respectively $ w(x_{i_j})$  ) if $x_{i_j}$ is not a source in $D$ (respectively $x_{i_j}$ is  a source in $D$)  and  $s$ is the least possible value. Then $ \{{x_{i_1}},\ldots,{x_{i_s}}\} $ is a maximal strong vertex cover of $ D $.     	
\end{lemma}

\begin{proof}  
Here  $  I(D) \subseteq (x_{i_1}^{{a_1}},\ldots,x_{i_s}^{{a_s}})$, where   $a_j= \max\{k,w(x_{i_j})\}$ (respectively $ w(x_{i_j})$  ) if $x_{i_j}$ is not a source in $D$ (respectively $x_{i_j}$ is  a source in $D$)  and  $s$ is the least possible value.	Let $C = \{{x_{i_1}},\ldots,{x_{i_s}}\}.$ By Lemma \ref{v.c}, $C$ is a  vertex cover of $ D $. Let $x_{i_j} \in  L_3(C).$ By Lemma \ref{L3}, $  N_D(x_{i_j}) \subset C.$ If $  N_D^{-}(x_{i_j}) =\phi,$ then  $  I(D) \subseteq (x_{i_1}^{a_1},\ldots,x_{i_{j-1}}^{a_{j-1}}, x_{i_{j+1}}^{a_{j+1}} ,\ldots,x_{i_s}^{a_{s}}).$ Since $s$ is the least possible value, its a contradiction. Therefore $  N_D^{-}(x_{i_j})    \neq \phi.$ Let  $  N_D^{-}(x_{i_j}) =\{{x_{m_1}},\ldots,{x_{m_t}}    \}.$

If $w(x_{m_1})  = k, \ldots , w(x_{m_t})  = k    $, then $  I(D) \subseteq (x_{i_1}^{a_1},\ldots,x_{i_{j-1}}^{a_{j-1}}, x_{i_{j+1}}^{a_{j+1}} ,\ldots,x_{i_s}^{a_{s}}).$ Again, its a contradiction, by the previous argument.  Without loss of generality, let $w(x_{m_1}) \neq k$. If  $x_{m_1}$  is a source vertex, then also  $  I(D) \subseteq (x_{i_1}^{a_1},\ldots,x_{i_{j-1}}^{a_{j-1}}, x_{i_{j+1}}^{a_{j+1}} ,\ldots,x_{i_s}^{a_{s}}).$ Again, its a contradiction, by the previous argument.  So $x_{m_1}  \in  V^*(D)  $.


	 Suppose $x_{m_1} \in L_1(C)$. That means  there is some  $x_{l_1} \in N_D^{+}(x_{k_1}) \cap C^c$. Here $({x_{m_1},x_{l_1}}) \in E(D)$. Since $x_{m_1}^{\min\{k,w(x_{m_1})\}}  \notin (x_{i_1}^{{a_1}},\ldots,x_{i_s}^{{a_s}})    $ and   $x_{l_1} \notin C$, we have   $x_{m_1}^{\min\{k,w(x_{m_1})\}}x_{l_1}^{\max\{k,w(x_{l_1})\}}\\  \notin (x_{i_1}^{{a_1}},\ldots,x_{i_s}^{{a_s}})   $. Thus $  I(D) \nsubseteq (x_{i_1}^{{a_1}},\ldots,x_{i_s}^{{a_s}})$, which is a contradiction.
	Therefore  $x_{m_1} \in L_2(C) \cup L_3(C)$.  Notice that  $ x_{m_1}  \in    N_D^{-}(x_{i_j})\cap V^+(D) \cap [L_2(C) \cup L_3(C)] $, i.e.,    $ x_{i_j} $ satisfies SVC condition
	on  $ C $. Hence $C$ is  strong.  Suppose $C$ is not maximal. That means,  there exists a strong vertex cover  $ C^{\prime}$   of $D$  such that  
	$C \subsetneq C^{\prime}$. Let $x_q \in  C^{\prime}  \setminus  C.$ Since $x_q \notin C$  and $C$ is a vertex cover of $D$, $N_D(x_q)  \subset C  $. Here   $N_D(x_q)  \subset  C^{\prime}$ and so by Lemma \ref{L3}, $x_q \in L_3(C^{\prime})$. Since $C^{\prime}$ is strong, there is some $x_{p}  \in N_D^{-}(x_{q}) \cap V^*(D) \cap [{L_2{(C^{\prime})}} \cup   {L_3{(C^{\prime})}} ]$. Note that $x_p \in C$,  $w(x_p) \neq k$, $x_q \notin C$ and $(x_p,x_q) \in E(D)$. Since $x_p$ is not a source,  $ x_p^{\max\{k,w(x_p)\}} \in \{x_{i_1}^{{a_1}},\ldots,x_{i_s}^{{a_s}}      \} $. 
	Therefore $  x_p^{\min\{k,w(x_p)\}}x_q^{\max\{k,w(x_q)\}} \notin (x_{i_1}^{{a_1}},\ldots,x_{i_s}^{{a_s}})$ and  so  $  I(D) \nsubseteq (x_{i_1}^{w_{i_1}},\ldots,x_{i_s}^{w_{i_s}})$, which is a contradiction. Hence $C$ is maximal.     	
\end{proof}

\begin{remark}
	Converse of the above lemma need not be true in general.

	\hspace*{0.5cm}For example consider the  $k-$edge weighted VEW path $D$ as in Figure \ref{fig.6}.  Then $I(D) =   (x_1^4x_2^{9},x_2^4x_3^4,x_3^4x_4^4)$. Using Macaulay $2$,  the strong vertex covers of $ D $ are $ \{x_1, x_3\},$ $ \{x_2, x_3\}$  and    $\{x_2,x_4\}$.  Note that $\{x_2,x_4\}$ is a maximal strong vertex cover, but $I(D) \nsubseteq    (x_2^{9},x_4^4)$  because    $x_2^4x_3^4 \notin  (x_2^{9},x_4^4)$.	
	\begin{figure}[!ht]
		\begin{tikzpicture}[scale=1.8]
			\begin{scope}[ thick, every node/.style={sloped,allow upside down}] 
				\definecolor{ultramarine}{rgb}{0.07, 0.04, 0.56} 
				\definecolor{zaffre}{rgb}{0.0, 0.08, 0.66}
				
				\draw [fill, black](0,0) --node {\midarrow}(1.5,0);  
				\draw [fill, black](1.5,0) --node {\midarrow}(3,0);
				\draw [fill, black](3,0) --node {\midarrow}(4.5,0);

				\draw[fill] [fill] (0,0) circle [radius=0.04];
				\draw[fill] [fill] (1.5,0) circle [radius=0.04];
				\draw[fill] [fill] (3,0) circle [radius=0.04];
				\draw[fill] [fill] (4.5,0) circle [radius=0.04];

				\node at (0,0.4) {$x_1$};
				\node at (1.5,0.4) {$x_2$};
				\node at (3,0.4) {$x_{3}$};  
				\node at (4.5,0.4) {$x_{4}$};
				
				\node at (0,-0.4) {$4$};
				\node at (1.5,-0.4) {$9$};
				\node at (3,-0.4) {$4$};  
				\node at (4.5,-0.4) {$4$};
				
				\node at (0.75,0.4) {$4$};
				
				\node at (2.25,0.4) {$4$};
				
				\node at (3.75,0.4) {$4$};

				\node at (2.3,-1) {$D$};
				

			\end{scope}
		\end{tikzpicture}
		\caption{A $k-$edge weighted VEW path $D$ of length $3$.}\label{fig.6}
	\end{figure}
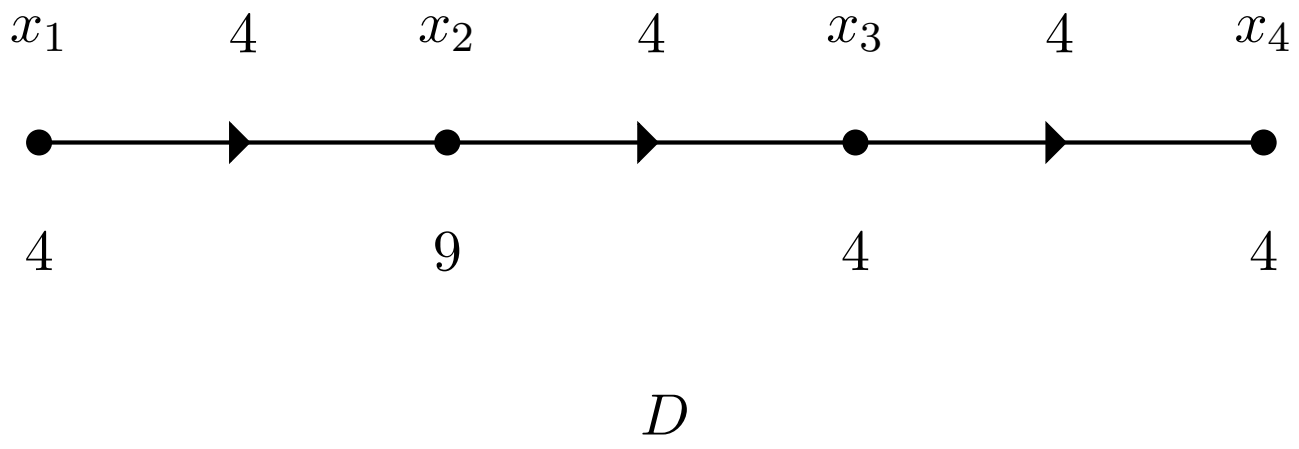

\end{remark}

We see that the converse of Lemma \ref{maximal} is true under certain condition on weight of each edge,  weights of vertices, and orientation of edges of $D$.  To prove the converse part, the following lemma is  important.

\begin{lemma}\label{maximal3}
	Let $ D $ be a  $k-$edge weighted VEW graph such that at most one edge is oriented into each vertex  and    $w(x) \neq k$ if $\deg_D(x)\geq 2 $ for all $x \in V(D)$.  Let $C$ be a strong  vertex cover of $D$ with $x_i \in  L_1(C) $ and $w(x_i)  \neq k$. Then there exists a strong vertex cover  $ C^{\prime}$   of $D$  such that  
	$C \subsetneq C^{\prime}$.
\end{lemma}

\begin{proof}
	
	Let $L =\{  x~|~x \in L_1(C) \cap V^*(D) \}=   \{x_{i_1},x_{i_2},\ldots,x_{i_l}\}  $.  By our  assumption  $L  \neq  \phi$.  Let $ J = [N_{D}^+ (x_{i_1})\cap {{C}}^c] \cup \cdots \cup  [N_{D}^+ (x_{i_l})\cap {{C}}^c]  = \{x_{j_1},x_{j_2},\ldots,x_{j_r}\}$. Let $C^{\prime} = C  \cup J$. Then    $ x_{i_m} \notin    L_1(C^{\prime}) $  because $ N_{D}^+ (x_{i_m})\cap {{C^{\prime}}}^c = \phi $ for $1 \leq m \leq l$.  Since  $J \subset C^c$ and  $C$ is a vertex cover of $D$, $N_D(x_{j_n}) \subseteq C \subset {{C^{\prime}}}$  for each $x_{j_n}  \in J$. By Lemma \ref{L3}, $J \subset L_3(C^{\prime}) $. We claim $C^{\prime}$ is a strong vertex cover of $D$.  
	Note that $     L_3 ({{{C}}}) \cup \{x_{j_1},x_{j_2},\ldots,x_{j_r}\}   \subseteq  L_3(C^{\prime})$. Let $x_l \in L_3(C)$. Then $ x_l $ satisfies SVC condition
	on  $ {C} $ because $C$ is strong. By Lemma \ref{svc1},  $x_l \in L_3(C^{\prime})$  and  $ x_l $ satisfies SVC condition
	on  $ C^{\prime} $.  Without loss of generality let $ x_{j_1} \in   N_{D}^+ (x_{i_1}) $.  
	Since $  x_{i_1} \in N_{D}^- (x_{j_1}) \cap V^*(D)\cap  [L_2(C^{\prime}) \cup  L_3(C^{\prime})]$,  $x_{j_1}$
	satisfies SVC condition on $ C^{\prime} $. By the similar argument, we  can show $x_{j_t}$
	satisfies SVC condition on $ C^{\prime} $ for $2 \leq t \leq r$.  	If $     L_3 ({{{C}}}) \cup \{x_{j_1},x_{j_2},\ldots,x_{j_r}\}   =  L_3(C^{\prime})$, then  each element of $L_3(C^{\prime})$  satisfies SVC condition on $ C^{\prime} $ and hence $ C^{\prime} $ is  strong.  Now we assume that  $     L_3 ({{{C}}}) \cup \{x_{j_1},x_{j_2},\ldots,x_{j_r}\}   \subsetneq  L_3(C^{\prime})$.
	Let  $x_m  \in   L_3(C^{\prime}) \setminus [L_3 ({{{C}}}) \cup \{x_{j_1},x_{j_2},\ldots,x_{j_r}\} ]$. Then $ x_m $ lies in the neighbourhood of  $ x_{j_t} $ for
	some $ t \in  [r]$.  Without loss of generality we can assume that $ x_{j_t} \in   N_{D}^+ (x_{i_1}) $. By definition of $D$,  $  N_{D}^- (x_{j_t})  =  \{x_{i_1}\}$.

	\textbf{Case (1)} Suppose  $x_m \in N_{D}^- (x_{j_t})$.  Then  $x_m = x_{i_1} $.
	
	Since $x_{i_1} \in   V^*(D)  ,$ there is $ (x_p,x_{i_1})  \in  E(D) $ for some $x_p \in  V(D)$.   If $\deg_D(x_p) = 1$, then $N_D(x_p) = \{x_{i_1}\}$.  Since  $x_{i_1}  \in   L_3(C^{\prime})$, by Lemma \ref{L3}, $N_D(x_{i_1}) \subset  C^{\prime}$  and  so  $ x_p \in  C^{\prime}   $. Here $x_p \notin J$ because  $ N_{D}^- (x_{p})  =  \phi$. This implies $ x_p \in  C$.  We know $ x_{i_1} \in C$. Then by Lemma \ref{L3},   $x_p  \in L_3(C)$. Since $ N_{D}^- (x_{p})  =  \phi$,  $x_p  $  does not satisfy the SVC condition on $C$. Its  a contradiction because $C$  is strong. Therefore  $\deg_D(x_p) \geq 2$ and by the definition of $D$, $w(x_p) \neq k$. Suppose  $x_p  \in  L_1(C^{\prime})$.  That means there exists some     $x_q \in N_{D}^+ (x_p)\cap {C^{\prime}}^c $.  Since $C \subsetneq  C^{\prime}$,  $x_q \in N_{D}^+ (x_p)\cap {C}^c $. Thus  $x_p  \in  L_1(C) $  and  so $x_p \in L$, which is a contradiction because each element of $L$ $  \notin  L_1(C^{\prime})$. Therefore $x_p  \notin  L_1(C^{\prime})$.    Then   $x_{p} \in N_D^{-}(x_{i_1}) \cap V^*(D) \cap [{L_2{(C^{\prime})}} \cup   {L_3{(C^{\prime})}} ]$, i.e., $ x_{i_1} = x_m $ satisfies SVC condition
	on  $ C^{\prime} $.

	\textbf{Case (2)} Suppose $x_m \in N_{D}^+ (x_{j_t})$.  Then $x_m \neq x_{i_1} $.               
	
	Note that  $(x_{i_1},x_{j_t})$ and $(x_{j_t},x_m)  \in  E(D)$.
	Since $\deg_D(x_{j_t}) \geq  2$, by the definition of $D$,  $w(x_{j_t}) \neq  k$.  This implies   $x_{j_t} \in N_D^{-}(x_m) \cap V^*(D) \cap   {L_3{(C^{\prime})}} $, i.e., $ x_m $ satisfies SVC condition
	on  $ C^{\prime} $.

	Therefore each element of $L_3(C^{\prime})$  satisfies SVC condition on $ C^{\prime} $. Hence $ C^{\prime} $ is  strong.
\end{proof}

\begin{theorem}\label{maximal2}  
	Let $ D $ be a  $k-$edge weighted VEW graph such that at most one edge is oriented into each vertex  and $w(x) \neq k$ if $\deg_D(x)\geq 2 $ for all $x \in V(D)$. Then $  I(D) \subseteq (x_{i_1}^{{a_1}},\ldots,x_{i_s}^{{a_s}})$, where   $a_j= \max\{k,w(x_{i_j})\}$   $(respectively~  w(x_{i_j}))$ if $x_{i_j}$ is not a source in $D$ (respectively $x_{i_j}$ is  a source in $D$)  and  $s$ is the least possible value, if and only if $ \{{x_{i_1}},\ldots,{x_{i_s}}\} $ is a maximal strong vertex cover of $ D $.            	
\end{theorem}

\begin{proof}
	If  $  I(D) \subseteq (x_{i_1}^{{a_1}},\ldots,x_{i_s}^{{a_s}})$, where   $a_j= \max\{k,w(x_{i_j})\}$ (respectively $ w(x_{i_j})$) if $x_{i_j}$ is not a source in $D$ (respectively $x_{i_j}$ is  a source in $D$)  and  $s$ is the least possible value, then by Lemma \ref{maximal}, $ \{{x_{i_1}},\ldots,{x_{i_s}}\} $ is a maximal strong vertex cover of $ D $.
	
	Now we assume that  $C= \{{x_{i_1}},\ldots,{x_{i_s}}\} $ is a maximal strong vertex cover of $ D $.
	We claim  $  I(D) \subseteq (x_{i_1}^{{a_1}},\ldots,x_{i_s}^{{a_s}})$, where   $a_j= \max\{k,w(x_{i_j})\}$ (respectively $ w(x_{i_j})$) if $x_{i_j}$ is not a source in $D$ (respectively $x_{i_j}$ is  a source in $D$)  and  $s$ is the least possible value.   Let $x_i^{\min\{k,w(x_i)\}}x_j^{\max\{k,w(x_j)\}}  \in I(D)$. If $x_j \in C,$ then  $x_i^{\min\{k,w(x_i)\}}x_j^{\max\{k,w(x_j)\}}  \in   (x_{i_1}^{{a_1}},\ldots,x_{i_s}^{{a_s}}) $. Suppose $x_j \notin C$.  Since $(x_i,x_j) \in E(D)$, $  x_j  \in  N_D^+(x_i)  \cap C^c$ and it implies $x_i  \in  L_1(C)$.  If $w(x_i) \neq k$,
	by  Lemma \ref{maximal3},  there exists a strong vertex cover  $ C^{\prime}$   of $D$  such that  
	$C \subsetneq C^{\prime}$, which is a contradiction because $C$  is maximal. So $w(x_i) = k$ and  $x_i^{\min\{k,w(x_i)\}}x_j^{\max\{k,w(x_j)\}} = x_i^kx_j^{\max\{k,w(x_j)\}}   \in   (x_{i_1}^{{a_1}},\ldots,x_{i_s}^{{a_s}}) $. Therefore
	$  I(D) \subseteq (x_{i_1}^{{a_1}},\ldots,x_{i_s}^{{a_s}})$. Suppose  $s$ is not the least possible value.  That means,   $  I(D) \subseteq (x_{i_1}^{{a_1}},\ldots,x_{i_s}^{{a_s}})$ for some $\{x_{j_1},\ldots,  x_{j_r} \} \subsetneq  \{x_{i_1},\ldots,  x_{i_s} \}   $, where $r  <  s$ and $r$ is the least possible value.  Then by Lemma \ref{maximal}, $\{x_{j_1},\ldots,  x_{j_r} \} $ is a maximal strong vertex cover of $ D $, which is a contradiction because $C$  is maxmal.        
\end{proof}

Next we prove the  equality of ordinary and symbolic powers of edge ideals of some class of $k-$edge weighted VEW rooted trees.

\begin{theorem}\label{tree}  
	Let $ D $ be a $k-$edge weighted VEW rooted tree with root $x_0$, $\deg_D(x_0) = 1$ and $w(x) \neq k$ if $\deg_D(x)\geq 2 $ for all $x \in V(D)$.  Then $ {I(D)}^{(s)} = {I(D)}^s $ for all $s \geq   2$.
\end{theorem}
\begin{proof}
	Let $N_D(x_0)  =  \{x_1\}$ and by definition of $D$, $(x_0,x_1) \in E(D)$. Here $N_D^-(x_1) = \{x_0\}$. Let $N_D^+(x_1) = \{x_2,x_3,\ldots,x_r\}$. Observe  that $I(D)  \subseteq  (\{x_i^{\max\{k,w(x_i)\}}~|~x_i \in V(D)  \setminus  \{x_0\}   \})    $ and  $I(D)  \nsubseteq  (\{x_i^{\max\{k,w(x_i)\}}~|~x_i \in V(D)  \setminus  \{x_0,x_p\}   \})   $  for any $x_p \in V(D)  \setminus  \{x_0\} $. Thus by Theorem \ref{maximal2}, $V(D)  \setminus  \{x_0\}$ is a maximal strong vertex cover of $D$.  Also $I(D)  \subseteq  (\{x_0^{w(x_0)}\} \cup \{x_i^{\max\{k,w(x_i)\}}~|~x_i \in V(D)  \setminus  \{x_1\}   \})    $ and  $I(D)  \nsubseteq  (\{x_0^{w(x_0)}\} \cup\{x_i^{\max\{k,w(x_i)\}}~|~x_i \in V(D)  \setminus  \{x_1,x_q\}   \})   $  for any $x_q \in V(D)  \setminus  \{x_1\} $. Thus by Theorem \ref{maximal2}, $V(D)  \setminus  \{x_1\}$ is a maximal strong vertex cover  of $D$. Let $C_1= V(D)  \setminus  \{x_0\}$ and  $C_2= V(D)  \setminus  \{x_1\}$.
	Suppose there exists a maximal strong vertex cover $C$ of $D$, which contains both $x_0$ and $x_1.$  Then we can write  $C= \{x_0,x_1,{x_{i_1}},\ldots,x_{i_{s-2}}\} $, where    $\{x_{i_1},\ldots,x_{i_{s-2}}  \}  \subseteq [V(D)\setminus \{x_0,x_1\}]$ is some vertex set.  By Theorem \ref{maximal2},  $  I(D) \subseteq (x_0^{w(x_0)},x_1^{\max\{k,w(x_1)\}},x_{i_1}^{\max\{k,w({x_{i_{1}}})\}},\ldots,x_{i_{s-2}}^{\max\{k,w({x_{i_{s-2}}})\}})$, where    $|C|=s$ is the least possible value. Since $x_0^{w(x_0)}x_1^{\max\{k,w(x_1)\}}$ is the only minimal generator of $I(D)$,  which involves  the vertex $x_0$, we have $  I(D) \subseteq (x_1^{\max\{k,w(x_1)\}},x_{i_1}^{\max\{k,w({x_{i_{1}}})\}},\ldots,x_{i_{s-2}}^{\max\{k,w({x_{i_{s-2}}})\}})$. That means $s$ is not  the least possible value and by Theorem \ref{maximal2}, its a contradiction.
	Hence	$C$ is not a maximal strong vertex cover of $D$. Thus $C_1$ and $C_2$ are the only maximal strong vertex covers of $D.$ Let $D^{\prime} = D \setminus \{x_0\}  $ and $D^{\prime\prime} = D  \setminus  \{x_0,x_1\} $ be the induced digraphs of $D.$      
	Here $ L_2(C_1) = \{x_1\}$, $L_3(C_1)  = V(D)  \setminus  \{x_0,x_1\} $ and  $w(x_i) \neq k$ if $\deg_D(x_i)\geq 2 $  for all $x_i \in C_1$. Then by Theorem \ref{minimalgenerator}, $I_{\subseteq C_1}  = (x_1^{\max\{k,w(x_1)\}}) + I(D^{\prime})    $.  Here $ L_1(C_2) = \{x_0\}$, $ L_2(C_2) = \{x_2,\ldots,x_r\}$, $L_3(C_2)  =  V(D)  \setminus  \{x_0,x_1,x_2,  \ldots, x_r\}  $  and  $w(x_i) \neq k$ if $\deg_D(x_i)\geq 2 $  for all $x_i \in C_2$. Then by Theorem \ref{minimalgenerator}, $I_{\subseteq C_2}  = (x_0,x_2^{\max\{k,w(x_2)\}},\ldots,x_r^{\max\{k,w(x_r)\}}) + I(D^{\prime\prime})    $. Let $I(D^{\prime\prime})  = (f_1,\ldots,f_t)     $. Hence  $I_{\subseteq C_1}  = (x_1^{\max\{k,w(x_1)\}}) + I(D^{\prime})  =  (x_1^{\max\{k,w(x_1)\}},x_1^{\min\{k,w(x_1)\}}\\x_2^{\max\{k,w(x_2)\}},\ldots,  x_1^{\min\{k,w(x_1)\}}x_r^{\max\{k,w(x_r)\}}, f_1,\ldots,f_t)$ and $I_{\subseteq C_2}  =   (x_0^{w(x_0)},x_2^{\max\{k,w(x_2)\}},\\\ldots,x_r^{\max\{k,w(x_r)\}}, f_1,\ldots,f_t)$.
	By Lemma \ref{cooper}, we have
	$   I(D)^{(s)} 
	= (I_{\subseteq C_1})^s \cap (I_{\subseteq C_2})^s   $. It is enough to prove that
	$   I(D)^{(s)} 
	= (I_{\subseteq C_1})^s \cap (I_{\subseteq C_2})^s \subseteq    I(D)^{s}    $.  We prove this by induction on $s.$ The case for $s=1$ is trivial. Let $m \in \mathcal{G}(I(D)^{(s)}) $. Then $m = \lcm(m_1,m_2)$ for some $m_1 \in \mathcal{G}((x_1^{\max\{k,w(x_1)\}},x_1^{\min\{k,w(x_1)\}}x_2^{\max\{k,w(x_2)\}},\ldots,  x_1^{\min\{k,w(x_1)\}}x_r^{\max\{k,w(x_r)\}}, f_1,\ldots,f_t))$ and $m_2 \in \mathcal{G}((x_0^{w_0},x_2^{\max\{k,w(x_2)\}},\ldots,x_r^{\max\{k,w(x_r)\}}, f_1,\ldots,f_t)).$
Therefore  $ m_1 =  (x_1^{\max\{k,w(x_1)\}})^{a_1}\\ (x_1^{\min\{k,w(x_1)\}}x_2^{\max\{k,w(x_2)\}})^{a_2}\ldots(x_1^{\min\{k,w(x_1)\}}x_r^{\max\{k,w(x_r)\}})^{a_r}(f_1)^{a_{r+1}}\cdots(f_t)^{a_{r+t}}   $  and
	$ m_2 =  (x_0^{w(x_0)})^{b_1 } (x_2^{\max\{k,w(x_2)\}})^{b_2}\ldots(x_r^{\max\{k,w_r\}})^{b_r}(f_1)^{b_{r+1}}\cdots(f_t)^{b_{r+t}} $ for some $a_i, b_i \geq 0$ with  $\displaystyle{\sum_{i=1}^{r+t} }a_i\\= s$ and $ \displaystyle{\sum_{i=1}^{r+t} }b_i= s$.  	  
	
	\textbf{Case (1)} Assume that $a_1 \neq 0.$
	
	If $b_1 \neq 0,$ then $x_0^{w(x_0)}x_1^{\max\{k,w(x_1)\}}$ is divisible by $m$ and notice that $\frac{m}{x_0^{w(x_0)}x_1^{\max\{k,w(x_1)\}}}$ $ \in    (x_1^{\max\{k,w(x_1)\}},x_1^{\min\{k,w(x_1)\}}x_2^{\max\{k,w(x_2)\}},\ldots,  x_1^{\min\{k,w(x_1)\}}x_r^{\max\{k,w(x_r)\}}, f_1,\ldots,f_t)^{s-1} \cap  (x_0^{w(x_0)},x_2^{\max\{k,w(x_2)\}},\ldots,x_r^{\max\{k,w(x_r)\}}, f_1,\ldots,f_t)^{s-1}= I(D)^{(s-1)}.$ Hence by induction hypothesis	$\frac{m}{x_0^{w(x_0)}x_1^{\max\{k,w(x_1)\}}}$ $ \in  I(D)^{s-1}$ and so $m \in I(D)^s.$
	
	If $b_2 \neq 0,$ then $x_1^{\min\{k,w(x_1)\}}x_2^{\max\{k,w(x_2)\}}$ is divisible by $m$ and  $\frac{m}{x_1^{\min\{k,w(x_1)\}}x_2^{\max\{k,w(x_2)\}}}$ $ \in   (x_1^{\max\{k,w(x_1)\}},x_1^{\min\{k,w(x_1)\}}x_2^{\max\{k,w(x_2)\}},\ldots,  x_1^{\min\{k,w(x_1)\}}x_r^{\max\{k,w(x_r)\}}, f_1,\ldots,f_t)^{s-1} \cap  (x_0^{w(x_0)},x_2^{\max\{k,w(x_2)\}},\ldots,x_r^{\max\{k,w(x_r)\}}, f_1,\ldots,f_t)^{s-1} = I(D)^{(s-1)}.$ Hence by induction hypothesis	$\frac{m}{x_1^{\min\{k,w(x_1)\}}x_2^{\max\{k,w(x_2)\}}}$ $ \in  I(D)^{s-1}$ and so $m \in I(D)^s.$ Similarly if $b_i \neq 0$ for some $i \in \{3,\ldots,r\}$, we can show    $m \in I(D)^s.$ If $b_1=\cdots=b_r=0,$ then $m_2 \in I(D)^s$ and hence $m \in I(D)^s.$	
	
	\textbf{Case (2)} Assume that $a_1 = 0.$
	Then $m_1 \in I(D)^s$ and so $m \in I(D)^s.$
\end{proof}


\begin{thebibliography}{AAAA}
	
\bibitem{kanoy1}
{A. Banerjee, B. Chakraborty, K. K. Das, M. Mandal and S. Selvaraja}, { Equality of ordinary and symbolic powers of edge ideals of weighted oriented graphs},   \textit{Communications in Algebra}   {\bf51} (2023), no. 4,  1575-1580.
	
	

	

  
  	\bibitem{bocci2016}
	{C. Bocci, S. Cooper, E. Guardo, B. Harbourne, M. Janssen, U. Nagel, A. Seceleanu, A. Van Tuyl and T. Vu}, {The Waldschmidt constant for squarefree monomial ideals}, \textit{J. Algebraic Combin.} {\bf 44} (2016), no. 4, 875-904.	
	

	
	
 
	
	\bibitem{cooper}	
	{S. Cooper, R. Embree, H. T.  H{\`a} and A. H. Hoefel}, {Symbolic powers of monomial ideals}, \textit{Proc. Edinb. Math. Soc.} (2) {\bf60} (2017), no. 1, 39–55.	






\bibitem{cpr22} L. Cruz, Y. Pitones\ and\ E. Reyes, { Unmixedness of some weighted oriented graphs}, \textit{J. Algebraic Combin.} {\bf 55} (2022), no.~2, 297--323.





	

\bibitem{gmsv18} P. Gimenez, J. Mart\'{i}nez-Bernal, A. Simis and R.H. Villarreal, { Symbolic powers of monomial ideals and Cohen-Macaulay vertex-weighted digraphs},  {\it Singularities, algebraic geometry, commutative algebra, and related topics},(2018) 491--510, Springer, Cham.

\bibitem{H.T-2018}
{H. T. H{\`a}, K.N. Lin, S. Morey, E. Reyes and R. H. Villarreal}, {Edge ideals of oriented graphs}, \textit{Internat. J. Algebra Comput.} 
{\bf29} (2019), no. 3, 535-559.




\bibitem{kblo22} S. Kara, J. Biermann, K. N. Lin and A. O'Keefe, { Algebraic invariants of weighted oriented graphs}, \textit{J. Algebraic Combin.} {\bf 55} (2022), no.~2, 461--491.



\bibitem{dipak}
{M. Kumar and D.K. Pradhan}, {Monomial ideals of VEW graphs}, \textit{J. Alg. Appl.} (2026).



 \bibitem{kumar1} M. Kumar, and R. Nanduri, { Regularity of powers of edge ideals of Cohen–Macaulay weighted oriented forests},  \textit{J. Algebraic Combin.}  {\bf 58} (2023), 867–893. 
 
 \bibitem{kumar2} M. Kumar and R. Nanduri, { Regularity of symbolic and ordinary powers of weighted oriented graphs and their upper bounds}, \textit{Comm. Algebra} {\bf53}   (2025), no.~6, 2565--2583 (19).
 
 \bibitem{kumar3} M. Kumar, R. Nanduri, and K. Saha, { Componentwise linearity of edge ideals of weighted oriented graphs}, \textit{J. Algebraic Combin.} \textbf{61(3)}  (2025), Paper No. 33, 19 pp..
 
 
 
\bibitem{mandal3}
{M. Mandal and D. K. Pradhan},  { Comparing symbolic powers of edge ideals of weighted oriented graphs},  \textit{J Algebr Comb} {\bf56} (2022), 453-474.		

\bibitem{mandal4}
{M. Mandal and D. K. Pradhan},  { Properties of symbolic powers of edge ideals of weighted oriented graphs}, \textit{Internat. J. Algebra
	Comput.} {\bf33} (2023), no. 05, 927-951. 
 
 
 
 \bibitem{mandal1}
 {M. Mandal and D. K. Pradhan}, {Regularity in weighted oriented graphs}, \textit{Indian J Pure Appl Math} {\bf52}   (2021), 1055–1071.
 
 \bibitem{mandal2}
 {M. Mandal and D. K. Pradhan}, { Symbolic powers in weighted oriented graphs}, \textit{Internat. J. Algebra
 	Comput.} {\bf31} (2021), no. 03,  533-549.
 
 
 
 
 \bibitem{mandal3}
 {M. Mandal and D. K. Pradhan},  { Comparing symbolic powers of edge ideals of weighted oriented graphs},  \textit{J Algebr Comb} {\bf56} (2022), 453-474.		
 
 \bibitem{mandal4}
 {M. Mandal and D. K. Pradhan},  { Properties of symbolic powers of edge ideals of weighted oriented graphs}, \textit{Internat. J. Algebra
 	Comput.} {\bf33} (2023), no. 05, 927-951. 
 
 
 
 
 

	
\bibitem{pitones}
{Y. Pitones, E. Reyes and J. Toledo}, {Monomial ideals of weighted oriented graphs}, \textit{Electron. J. Combin.} {\bf26} (2019), no. 3.

	
	
	
\bibitem{simis}
{A. Simis, W. Vasconcelos and R. H. Villarreal, On the ideal theory of graphs}, \textit{J. Algebra} {\bf167} (1994), 389–416.
	
	

\bibitem{zhu}
{G. Zhu, L. Xu, H. Wang and Z. Tang}, {Projective dimension and regularity of edge ideal of some weighted oriented graphs}, \textit{Rocky MT J. Math.} {\bf49} (2019), no. 4, 1391-1406.





\end{thebibliography}
\end{document}